\documentclass[11pt]{elsarticle}

\usepackage[a4paper,margin=1in]{geometry}
\usepackage{amsmath,amssymb,amsthm,mathtools}
\usepackage{graphicx,subcaption,booktabs,array}
\usepackage[dvipsnames]{xcolor}
\usepackage[colorlinks=true,linkcolor=blue!60!black,citecolor=green!40!black,urlcolor=blue!60!black]{hyperref}
\usepackage[capitalise,nameinlink]{cleveref}
\usepackage{orcidlink}
\usepackage{enumitem}
\usepackage[section]{placeins}
\usepackage{tikz}
\usetikzlibrary{arrows.meta,decorations.pathmorphing,shapes.geometric}

\theoremstyle{plain}
\newtheorem{theorem}{Theorem}[section]
\newtheorem{lemma}[theorem]{Lemma}
\newtheorem{proposition}[theorem]{Proposition}
\newtheorem{corollary}[theorem]{Corollary}
\theoremstyle{definition}
\newtheorem{definition}[theorem]{Definition}
\newtheorem{assumption}[theorem]{Assumption}
\newtheorem{problem}[theorem]{Problem}
\newtheorem{algorithm}[theorem]{Algorithm}
\theoremstyle{remark}
\newtheorem{remark}[theorem]{Remark}
\numberwithin{equation}{section}

\newcommand{\R}{\mathbb{R}}
\newcommand{\C}{\mathbb{C}}
\newcommand{\N}{\mathbb{N}}
\newcommand{\dd}{\,\mathrm{d}}
\newcommand{\ii}{\mathrm{i}}
\newcommand{\e}{\mathrm{e}}
\newcommand{\Om}{\Omega}
\newcommand{\W}{\mathcal{W}}
\newcommand{\Sl}{\mathcal{S}}
\newcommand{\Dl}{\mathcal{D}}
\newcommand{\uinc}{u^{\mathrm{inc}}}
\newcommand{\Hhalf}{H^{1/2}}
\newcommand{\Hmhalf}{H^{-1/2}}
\newcommand{\Htilde}{\widetilde{H}^{1/2}}
\newcommand{\Lam}{\Lambda}
\newcommand{\nrm}[1]{\lVert #1 \rVert}
\newcommand{\abs}[1]{\lvert #1 \rvert}
\newcommand{\dual}[2]{\langle #1,#2\rangle}
\DeclareMathOperator{\Real}{Re}
\DeclareMathOperator{\Imag}{Im}
\crefname{assumption}{Assumption}{Assumptions}
\crefname{problem}{Problem}{Problems}
\crefname{algorithm}{Algorithm}{Algorithms}

\makeatletter
\def\ps@pprintTitle{%
	\let\@oddhead\@empty\let\@evenhead\@empty
	\def\@oddfoot{\hfil\thepage\hfil}\let\@evenfoot\@oddfoot}
\g@addto@macro\appendix{%
	\renewcommand{\@seccntformat}[1]{%
		\ifcsname #1name\endcsname\csname #1name\endcsname~\fi
		\csname the#1\endcsname\quad
	}%
}
\makeatother

\begin{document}
\begin{frontmatter}
\title{Shape optimization of waveguide junctions with Boundary Integral Neural Networks}

\author[sico]{Mehdi Elasmi\,\orcidlink{0000-0002-7252-9339}\corref{cor1}}
\ead{mehdi.elasmi@sico-solutions.de}
\author[KIT]{Tim Laufer\,\orcidlink{0009-0002-1259-1824}}
\ead{tim.laufer@kit.edu}
\author[ENS]{Nilo Schwencke\,\orcidlink{0009-0006-6749-1619}}
\ead{nilo.schwencke@ens-lyon.fr}
\author[KIT]{Willy Dörfler\,\orcidlink{0000-0003-1558-9236}}
\ead{willy.doerfler@kit.edu}

\cortext[cor1]{Corresponding author}

\affiliation[sico]{organization={sico-solutions, scientific and technical solutions},
	addressline={Lehenstr.~30}, 
	city={Stuttgart},
	citysep={},
	postcode={70180}, 
	country={Germany}}
\affiliation[KIT]{organization={Institute for Applied and Numerical Mathematics, Karlsruhe Institute of Technology},
	addressline={Englerstr.~2}, 
	city={Karlsruhe},
	citysep={},
	postcode={76131}, 
	country={Germany}}
\affiliation[ENS]{organization={ENS de Lyon, CNRS, Université Claude Bernard Lyon 1, LIP, UMR 5668},
	city={Lyon cedex},
	citysep={},
	postcode={69342},
	country={France}}
\begin{abstract}
We consider time-harmonic scattering of a guided mode at a two-dimensional junction connecting two semi-infinite waveguides with Dirichlet walls. The problem is reduced to the bounded junction by exact Dirichlet-to-Neumann (DtN) operators on the ports and recast as a direct boundary integral equation, whose unknown Cauchy data are represented by a Boundary Integral Neural Network (BINN) trained on the residual of the collocated equation. Our goal is to optimize the shape of the junction such that the transmitted energy is maximal. The walls are parametrized by Non-Uniform Rational B-Spline (NURBS) curves with $C^1$ coupling to the guides, and we propose a BINN-based shape optimization: a trust-region method with a BINN that receives the shape parameters and the wave number as additional inputs and serves as a differentiable surrogate of the transmission, followed near the optimum by a trust-region quasi-Newton method with shape gradients from a forward and an adjoint BINN. The first phase explores the design space non-locally, the second refines the design locally with the accuracy of a BINN trained for a single shape. In numerical studies, the BINN accurately reproduces boundary element solutions, including those of strongly reflecting junctions. For a sharp S-bend, the optimization with a broadband objective and a bending-energy penalty yields a smooth junction that transmits almost all of the incident energy over the design band and coincides with the design of an adjoint-based optimization with a boundary element method.
\end{abstract}

\end{frontmatter}

\section{Introduction}\label{sec:intro}

Junctions, bends, and tapers connect straight waveguides in acoustic ducts, microwave circuits, and integrated photonics. Their geometry determines how much of the energy carried by an incoming mode is transmitted and how much is reflected or converted into other modes, and the design of junctions with high transmission is a classical shape optimization problem \cite{JensenSigmund2011,Ott:2015}. In two dimensions and for time-harmonic fields, both the acoustic pressure in a guide with sound-soft walls and the out-of-plane electric field of a Transverse Electric (TE) wave in a parallel-plate guide with perfectly conducting walls satisfy the Helmholtz equation with homogeneous Dirichlet boundary conditions \cite{Collin1991}. For this model problem, we seek junction shapes that transmit as much of the incident energy as possible. An optimization of this kind requires the scattering solution, and the derivative of the transmission with respect to the shape, for many geometries.

Neural networks offer a way to represent such geometry-dependent solutions. In particular, Physics-Informed Neural Networks (PINNs) \cite{RaissiPerdikarisKarniadakis2019} approximate the solution of a boundary value problem by a neural network whose parameters minimize the residual of the differential equation and the boundary conditions at collocation points. Since the network is differentiable with respect to its inputs, geometry or design parameters can be supplied as additional inputs, and derivatives of a target functional with respect to these parameters are available by automatic differentiation \cite{SunSenguptaJuniper2023}. For the waveguide junction, this approach was followed in \cite{Laufer2023}: the junction was modelled as a Non-Uniform Rational B-Spline (NURBS) surface, the scattering problem was solved by Self-Adaptive PINNs (SA-PINNs) \cite{McClennyBragaNeto2023}, and the shape gradient of the transmission was obtained from the continuous shape derivative of \cite{Ott:2015}, which requires the solution of one auxiliary boundary value problem per design parameter. The method was found to be restricted to moderate wave numbers. This is in line with the spectral bias of neural networks \cite{Rahaman2019} and with the stiffness of the PINN loss for oscillatory solutions \cite{WangYuPerdikaris2022}. In \cite{DoerflerElasmiLaufer2026}, the range of accessible wave numbers was extended by splitting the total field into a tapered continuation of the incoming wave and a scattered remainder, which turns the homogeneous problem into one with interior sources and improves the propagation of information during training.

In this work, we pursue a different route and remove the volume residual altogether. Because the fundamental solution of the Helmholtz equation is known explicitly, the field inside the junction is determined by its Cauchy data on the boundary through Green's representation formula, and these data satisfy a boundary integral equation \cite{ColtonKress2019,McLean2000,SauterSchwab2011,Steinbach2008}. Neural networks are then only needed for one-dimensional boundary densities. Neural solvers built on boundary integral equations have recently been proposed for potential and elasticity problems \cite{SunEtAl2023BINN,LinEtAl2023BINet,NagyHuberRoth2024} and for interior and exterior acoustic problems \cite{QuEtAl2024}. To the best of the authors' knowledge, such methods have neither been combined with the exact radiation conditions of waveguides nor been used for shape optimization.

We formulate the scattering problem on the junction with exact Dirichlet-to-Neumann (DtN) port conditions \cite{Goldstein1982,KellerGivoli1989,HarariEtAl1998} and recall its well-posedness up to trapped modes and the energy balance that defines the transmission coefficient. Based on this, we show that the classical characterization of Cauchy data carries over to the direct boundary integral equation imposed on the whole boundary of the junction, with the port fluxes eliminated by the DtN operators: the integral equation is equivalent to the scattering problem for every admissible wave number (\cref{thm:equivalence}). The remaining unknowns are represented by a Boundary Integral Neural Network (BINN), following the terminology of \cite{SunEtAl2023BINN,QuEtAl2024}. We validate the BINN against a Boundary Element Method (BEM) for junctions between guides of equal and different widths, including junctions that reflect most of the incident energy. For the design problem, we parametrize the walls by NURBS curves with $C^1$ coupling to the guides (\cref{cor:c1}) and maximize the transmission over a band of wave numbers with a bending-energy regularization. To solve it, we propose a BINN-based shape optimization in two phases. The first, \cref{alg:shape}, is a trust-region method in which a parametric BINN, trained on the integral equations of sampled shapes and wave numbers, provides the transmission and its shape gradient, and candidates are checked by re-training the network. Near the optimum, where the parametric network is not accurate enough to resolve the remaining improvements, we refine the design by a trust-region quasi-Newton method (\cref{alg:refine}). Its shape gradients follow from the Hadamard formula of the shape derivative with an adjoint state, which solves a scattering problem of the same type with a source on the right port; both the state and the adjoint state are learned by BINNs for the current shape. As a local method, the refinement alone may stall at a poor stationary point, whereas the parametric BINN guides the first phase by the behaviour of the objective over whole trust regions; hence we combine both.

The article is organized as follows. \Cref{sec:problem} introduces the scattering problem and its reduction to the junction, and \cref{sec:bie} derives the boundary integral formulation and its equivalence to the scattering problem. The quadrature, the neural network ansatz, and the training are described in \cref{sec:discretization}, and \cref{sec:shape} is devoted to the parametrization of the walls and the BINN-based shape optimization. Numerical studies for the direct problem and the shape optimization are presented in \cref{sec:numerics}, and \cref{sec:conclusions} concludes. \Cref{app:consistency} analyses the consistency error of the plain Gauss rule at the logarithmic singularity, which motivates the quadrature used in this work, \cref{app:surrogate} examines the accuracy of the parametric network in and outside its trust region, and \cref{app:regularization} illustrates the role of the bending energy.

\section{Scattering at a waveguide junction}\label{sec:problem}

\subsection{Geometry and modes}
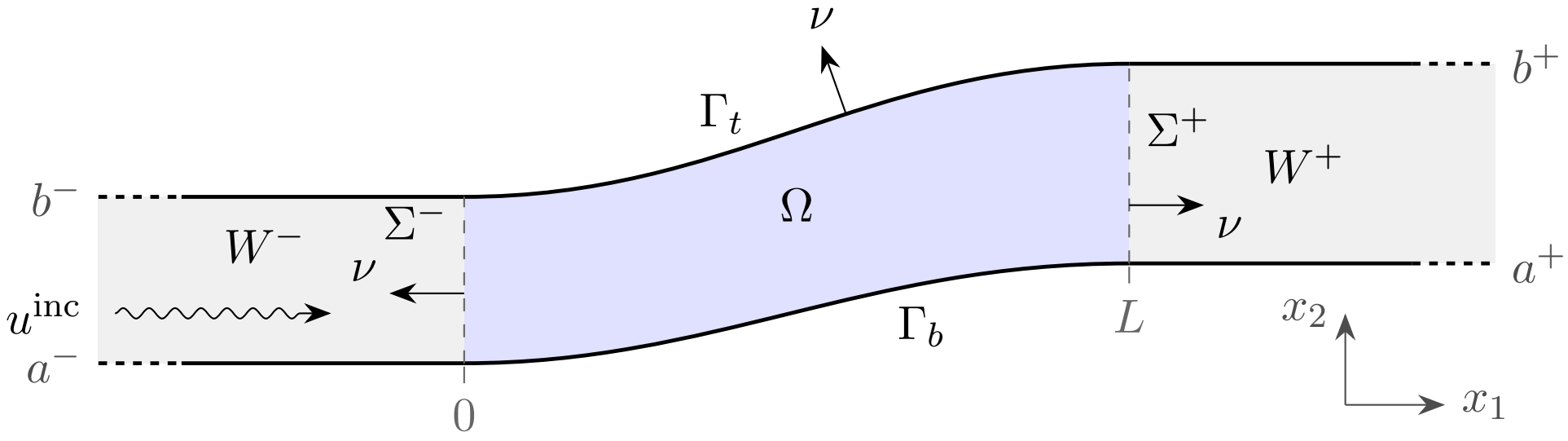
\begin{figure}[!htbp]
\centering
\begin{tikzpicture}[scale=1.35, >={Stealth[length=2.2mm]}, wall/.style={line width=0.9pt}]
  \fill[blue!12] (0,0) .. controls (1.5,0) and (2.4,0.6) .. (4,0.6) -- (4,1.8)
                 .. controls (2.4,1.8) and (1.6,1) .. (0,1) -- cycle;
  \fill[black!6] (-2.2,0) rectangle (0,1);
  \fill[black!6] (4,0.6) rectangle (6.2,1.8);
  \draw[wall] (-1.7,0) -- (0,0) (-1.7,1) -- (0,1);
  \draw[wall, dash pattern=on 2pt off 2pt] (-2.2,0) -- (-1.7,0) (-2.2,1) -- (-1.7,1);
  \draw[wall] (4,0.6) -- (5.7,0.6) (4,1.8) -- (5.7,1.8);
  \draw[wall, dash pattern=on 2pt off 2pt] (5.7,0.6) -- (6.2,0.6) (5.7,1.8) -- (6.2,1.8);
  \draw[wall] (0,0) .. controls (1.5,0) and (2.4,0.6) .. (4,0.6);
  \draw[wall] (0,1) .. controls (1.6,1) and (2.4,1.8) .. (4,1.8);
  \draw[dashed, black!60] (0,0) -- (0,1) (4,0.6) -- (4,1.8);
  \node at (2.0,0.95) {$\Om$};
  \node at (-1.2,0.72) {$W^-$};
  \node at (5.05,1.2) {$W^+$};
  \node[left] at (0,0.86) {$\Sigma^-$};
  \node[right] at (4,1.42) {$\Sigma^+$};
  \node at (2.75,0.22) {$\Gamma_b$};
  \node at (1.55,1.5) {$\Gamma_t$};
  \draw[->] (0,0.42) -- (-0.45,0.42) node[above left=-1pt] {$\nu$};
  \draw[->] (4,0.95) -- (4.45,0.95) node[below right=-1pt] {$\nu$};
  \draw[->] (2.3,1.49) -- ++(-0.15,0.42) node[above] {$\nu$};
  \draw[->, decorate, decoration={snake, amplitude=1.2pt, segment length=6pt, post length=2.5mm}]
       (-2.1,0.3) -- (-0.8,0.3);
  \node[left] at (-2.2,0.3) {$\uinc$};
  \node[left, black!70] at (-2.2,0) {$a^-$};
  \node[left, black!70] at (-2.2,1) {$b^-$};
  \node[right, black!70] at (6.2,0.6) {$a^+$};
  \node[right, black!70] at (6.2,1.8) {$b^+$};
  \draw[->, black!70] (5.3,-0.25) -- (5.9,-0.25) node[right] {$x_1$};
  \draw[->, black!70] (5.3,-0.25) -- (5.3,0.3) node[left] {$x_2$};
  \draw[black!60] (0,-0.12) -- (0,-0.02) node[pos=0, below] {$0$};
  \draw[black!60] (4,0.48) -- (4,0.58) node[pos=0, below] {$L$};
\end{tikzpicture}
\caption{Waveguide junction: the bounded junction $\Om$ with walls $\Gamma_b,\Gamma_t$ connects the semi-infinite guides $W^\pm$ through the ports $\Sigma^\pm$; the incident mode $\uinc$ enters from the left. The coordinates $x_1$ and $x_2$ run along and across the guides. The ports may differ in height and width.}
\label{fig:geometry}
\end{figure}

Let $x := (x_1,x_2)\in \R^2$, where $x_1$ is the coordinate along and $x_2$ the coordinate across the guides, and let $e_1 := (1,0)^\top$. The left and right port lie at $x_1 = 0$ and $x_1 = L$, $L>0$, and $a^\pm < b^\pm$ are the lower and upper walls of the left ($-$) and right ($+$) guide, whose widths are $w^\pm := b^\pm - a^\pm$. The semi-infinite guides and the ports are
\begin{align*}
W^- &:= (-\infty,0)\times(a^-,b^-), & W^+ &:= (L,\infty)\times(a^+,b^+),\\
\Sigma^- &:= \{0\}\times(a^-,b^-), & \Sigma^+ &:= \{L\}\times(a^+,b^+).
\end{align*}
The junction $\Om\subset(0,L)\times\R$ is a bounded domain with $\partial\Om = \overline{\Sigma^-}\cup\Gamma_b\cup\overline{\Sigma^+}\cup\Gamma_t$, where the walls $\Gamma_b$ and $\Gamma_t$ are arcs connecting the lower and the upper port endpoints, respectively; $\Gamma := \Gamma_b\cup\Gamma_t$. The waveguide is $\W := W^-\cup\Sigma^-\cup\Om\cup\Sigma^+\cup W^+$. We denote the outward unit normal of $\Om$ by $\nu$, so $\nu = -e_1$ on $\Sigma^-$ and $\nu = e_1$ on $\Sigma^+$. The setting is sketched in \cref{fig:geometry}.

\begin{assumption}\label{ass:geometry}
$\Om$ is a bounded, simply connected Lipschitz domain, $\R^2\setminus\overline\Om$ is connected, and $\W$ is a Lipschitz domain.
\end{assumption}

On each port, the Dirichlet eigenpairs of $-\partial_{x_2}^2$ on $(a^\pm,b^\pm)$ are
\begin{equation}\label{eq:modes}
\theta_n^\pm(x_2) = \sqrt{2/w^\pm}\,\sin\big(n\pi(x_2-a^\pm)/w^\pm\big), \qquad \mu_n^\pm = n\pi/w^\pm, \qquad n\in\N,
\end{equation}
and $\{\theta_n^\pm\}_n$ is an orthonormal basis of $L^2(a^\pm,b^\pm)$. For a wave number $k>0$ we define the longitudinal wave numbers
\begin{equation}\label{eq:lambda}
\lambda_n^\pm := \begin{cases} \sqrt{k^2-(\mu_n^\pm)^2}, & k > \mu_n^\pm,\\ \ii\sqrt{(\mu_n^\pm)^2-k^2}, & k<\mu_n^\pm,\end{cases}
\end{equation}
and the number $N^\pm := \#\{n: \mu_n^\pm<k\}$ of propagating modes, see, e.g., \cite{Ott:2015,Collin1991}.

\begin{assumption}\label{ass:k}
$k\neq \mu_n^\pm$ for all $n\in\N$ (no cut-off frequency), and $k>\mu_1^-$ (the first mode propagates in $W^-$).
\end{assumption}

For $v\in L^2(\Sigma^\pm)$ we write $v_n := (v,\theta_n^\pm)_{L^2(\Sigma^\pm)}$. The space
\[
\Htilde(\Sigma^\pm) := \Big\{v\in L^2(\Sigma^\pm): \nrm{v}^2_{\Htilde} := \sum_{n\in\N}\mu_n^\pm\abs{v_n}^2<\infty\Big\}
\]
coincides with the Lions--Magenes space $H^{1/2}_{00}(\Sigma^\pm) = [L^2(\Sigma^\pm),H^1_0(\Sigma^\pm)]_{1/2}$, i.e., the space of functions whose extension by zero to $\partial\Om$ lies in $\Hhalf(\partial\Om)$. Its dual $\Hmhalf(\Sigma^\pm)$ carries the norm $\nrm{f}^2_{\Hmhalf} = \sum_n(\mu_n^\pm)^{-1}\abs{f_n}^2$, and $\dual{f}{v} := \sum_n f_n\overline{v_n}$ extends the $L^2$ inner product, see \cite[Ch.~1, Thm.~11.7]{LionsMagenes1972}, \cite[Ch.~3]{McLean2000}.

\begin{definition}[DtN operator {\cite{Goldstein1982,KellerGivoli1989,HarariEtAl1998,Ott:2015}}]
The Dirichlet-to-Neumann operator $\Lam^\pm:\Htilde(\Sigma^\pm)\to\Hmhalf(\Sigma^\pm)$ is
\begin{equation}\label{eq:dtn}
\Lam^\pm v := \sum_{n\in\N}\ii\lambda_n^\pm v_n\,\theta_n^\pm.
\end{equation}
\end{definition}
Since $\abs{\lambda_n^\pm}^2 = \abs{k^2-(\mu_n^\pm)^2}\le k^2+(\mu_n^\pm)^2$, the operator $\Lam^\pm$ is bounded.

\subsection{The scattering problem}
Time-harmonic fields $U(x,t) = \Real\big(u(x)\e^{-\ii\omega t}\big)$ lead to the Helmholtz equation $\Delta u+k^2u = 0$ with $k = \omega/c$. The incident wave is the first mode of the left guide,
\begin{equation}\label{eq:uinc}
\uinc(x) := A\,\e^{\ii\lambda_1^-x_1}\theta_1^-(x_2), \qquad A\in\C\setminus\{0\},
\end{equation}
and we normalize with $A := \sqrt{w^-/2}$, so that $\uinc(x) = \e^{\ii\lambda_1^-x_1}\sin(\pi(x_2-a^-)/w^-)$.

In the guide $W^+$, separation of variables shows that every $u\in H^1_{\mathrm{loc}}(\overline{W^+})$ with $\Delta u+k^2u = 0$ in $W^+$ and $u = 0$ on $\partial W^+\setminus\Sigma^+$ has the modal expansion
\[
u(x_1,\cdot) = \sum_{n\in\N}\Big(\alpha_n\e^{\ii\lambda_n^+(x_1-L)}+\beta_n\e^{-\ii\lambda_n^+(x_1-L)}\Big)\theta_n^+, \qquad x_1>L,
\]
with $\alpha_n,\beta_n\in\C$, see \cite{Goldstein1982,Ott:2015}. For propagating modes, the terms with $\alpha_n$ carry energy to the right; for evanescent modes, they decay as $x_1\to\infty$, whereas the terms with $\beta_n$ grow exponentially. Accordingly, $u$ is called \emph{outgoing} in $W^+$ if $\beta_n = 0$ for all $n$; analogously, a field in $W^-$ is outgoing if its expansion contains only the terms $\e^{-\ii\lambda_n^-x_1}$.

\begin{problem}[Scattering problem]\label{prob:full}
Find $u\in H^1_{\mathrm{loc}}(\overline\W)$ such that
\begin{align*}
\Delta u+k^2u &= 0 &&\text{in } \W,\\
u &= 0 &&\text{on } \partial\W,\\
u-\uinc & \text{ is outgoing} &&\text{in } W^-,\\ 
u &\text{ is outgoing} &&\text{in } W^+.
\end{align*}
\end{problem}

Let $H^1_\Gamma(\Om) := \{v\in H^1(\Om): v|_\Gamma = 0\}$. For $v\in H^1_\Gamma(\Om)$ the trace on $\Sigma^\pm$ lies in $\Htilde(\Sigma^\pm)$, because its extension by zero is the trace on $\partial\Om$, see \cite[Ch.~3]{McLean2000}, \cite[Sec.~1.5]{Grisvard1985}. Replacing the radiation conditions by the DtN conditions of \cref{prop:truncation} below, Green's formula leads to the following variational problem on the junction.

\begin{problem}[Junction problem]\label{prob:junction}
Find $u\in H^1_\Gamma(\Om)$ such that
\[
a(u,v) = \ell(v) \qquad \text{for all } v\in H^1_\Gamma(\Om),
\]
where
\begin{align*}
a(u,v) &:= \int_\Om\big(\nabla u\cdot\nabla\overline v - k^2u\overline v\big)\dd x - \dual{\Lam^-u}{v}_{\Sigma^-} - \dual{\Lam^+u}{v}_{\Sigma^+},\\
\ell(v) &:= -2\dual{\Lam^-\uinc}{v}_{\Sigma^-} = -2\ii\lambda_1^-A\,\overline{v_1^-}.
\end{align*}
\end{problem}

\begin{lemma}[Reduction to the junction {\cite{Goldstein1982,HarariEtAl1998,Ott:2015}}]\label{prop:truncation}
Let \cref{ass:geometry,ass:k} hold. A field $u$ as above is outgoing in $W^+$ if and only if $\partial_\nu u = \Lam^+u$ on $\Sigma^+$, and $u-\uinc$ is outgoing in $W^-$ if and only if $\partial_\nu u = \Lam^-u-2\Lam^-\uinc$ on $\Sigma^-$, understood for the modal coefficients of the traces. The restriction $u\mapsto u|_\Om$ is a bijection between the solutions of \cref{prob:full} and those of \cref{prob:junction}; the inverse extends $u$ into $W^+$ by $\sum\limits_{n \in \N} u^+_n\e^{\ii\lambda^+_n(x_1-L)}\theta^+_n$ and into $W^-$ by $\uinc+\sum\limits_{n \in \N} (u_n^- - A\delta_{n1})\e^{-\ii\lambda_n^-x_1}\theta_n^-$, where $u_n^\pm$ are the modal coefficients of $u|_{\Sigma^\pm}$.
\end{lemma}

\subsection{Energy balance and transmission}
Let $u$ solve \cref{prob:junction}. The outgoing amplitudes are
\begin{equation}\label{eq:coefficients}
t_n := u_n^+, \qquad r_n := u_n^- - A\,\delta_{n1}, \qquad n\in\N,
\end{equation}
i.e., the modal coefficients of the transmitted field on $\Sigma^+$ and of the reflected field $u-\uinc$ on $\Sigma^-$.

\begin{lemma}[Energy balance {\cite{Ott:2015}}]\label{lem:energy}
Every solution of \cref{prob:junction} satisfies
\begin{equation}\label{eq:energy}
\sum_{n=1}^{N^-}\lambda_n^-\abs{r_n}^2 + \sum_{n=1}^{N^+}\lambda_n^+\abs{t_n}^2 = \lambda_1^-\abs{A}^2 .
\end{equation}
\end{lemma}
In the present notation, \eqref{eq:energy} follows from $\Imag a(u,u) = \Imag\ell(u)$ in \cref{prob:junction}, since $\ii\lambda_n^\pm$ is real for evanescent modes.

\begin{definition}[Transmission and reflection]\label{def:transmission}
The transmission and reflection coefficients are
\[
T := \frac{1}{\lambda_1^-\abs{A}^2}\sum_{n=1}^{N^+}\lambda_n^+\abs{t_n}^2, \qquad
R := \frac{1}{\lambda_1^-\abs{A}^2}\sum_{n=1}^{N^-}\lambda_n^-\abs{r_n}^2 .
\]
The summands $T_n := \lambda_n^+\abs{t_n}^2/(\lambda_1^-\abs{A}^2)$, $n = 1,\dots,N^+$, are the fractions of the incident energy transmitted in the $n$-th mode of the right guide, so that $T = \sum_{n=1}^{N^+}T_n$.
\end{definition}
By \cref{lem:energy}, $R+T = 1$ and $0\le T\le1$. In terms of the trace on $\Sigma^+$, $\lambda_1^-\abs{A}^2T = \Imag\dual{\Lam^+u}{u}_{\Sigma^+} = \Imag\int_{\Sigma^+}\partial_\nu u\,\overline u\dd s$ is the energy flux through $\Sigma^+$; this is the definition used in \cite{Ott:2015,Laufer2023}.

\begin{lemma}[Well-posedness {\cite{Goldstein1982}}]\label{thm:wellposed}
Let \cref{ass:geometry,ass:k} hold.
\begin{enumerate}[label=(\roman*)]
\item \Cref{prob:junction} is a Fredholm problem of index zero.
\item Every solution of the homogeneous problem ($A=0$) has $t_n = r_n = 0$ for all propagating modes, i.e., it decays exponentially in $W^\pm$ after extension by \cref{prop:truncation} (trapped modes).
\item If $k$ is not a trapped-mode wave number, \cref{prob:junction} has a unique solution $u$, and $\nrm{u}_{H^1(\Om)}\le C\abs{A}$ with a constant $C>0$ that depends on $\Om$ and $k$ but not on $A$.
\end{enumerate}
\end{lemma}
Parts (i) and (iii) are due to \cite{Goldstein1982}: the evanescent part of $-\Lam^\pm$ is nonnegative and the propagating part has finite rank, so $a$ is a compact perturbation of a coercive form. Part (ii) follows from \cref{lem:energy} with $A=0$.

Since trapped modes do occur, for instance in guides with symmetric obstacles \cite{EvansLevitinVassiliev1994,LintonMcIver2007}, we assume in the following that $k$ is not a trapped-mode wave number.

\section{Boundary integral formulation}\label{sec:bie}

\subsection{Potentials}
For $x,y\in\R^2$, $x\neq y$, let $G(x,y) := \tfrac{\ii}{4}H_0^{(1)}(k\abs{x-y})$ denote the radiating fundamental solution of $\Delta+k^2$, with the Hankel functions $H_l^{(1)} = J_l+\ii Y_l$, $l\in\{0,1\}$, \cite[§10.2]{DLMF}, see, e.g., \cite[Ch.~9]{McLean2000}. For $x\in\R^2\setminus\partial\Om$, $q\in\Hmhalf(\partial\Om)$, and $\varphi\in\Hhalf(\partial\Om)$ we define the single and double layer potentials
\begin{align*}
	(\Sl q)(x) &:= \int_{\partial\Om}G(x,y)\,q(y)\dd s_y, \\
	(\Dl\varphi)(x) &:= \int_{\partial\Om}\partial_{\nu(y)}G(x,y)\,\varphi(y)\dd s_y,
\end{align*}
and the boundary integral operators $V := \gamma_0\Sl$ and $K := \tfrac12(\gamma_0^-+\gamma_0^+)\Dl$, where $\gamma_0^-$ and $\gamma_0^+$ denote the traces from $\Om$ and from $\Om^c := \R^2\setminus\overline\Om$, respectively, and $\gamma_1^\pm$ the corresponding normal derivatives with respect to $\nu$.

\begin{lemma}[Mapping properties and jump relations {\cite{Costabel1988}, \cite[Chs.~6--7]{McLean2000}}]\label{lem:jumps}
Under \cref{ass:geometry}, $\Sl:\Hmhalf(\partial\Om)\to H^1_{\mathrm{loc}}(\R^2)$ and $\Dl:\Hhalf(\partial\Om)\to H^1(\Om)\times H^1_{\mathrm{loc}}(\overline{\Om^c})$ are bounded. Their images solve the Helmholtz equation in $\R^2\setminus\partial\Om$, and
\begin{align*}
\gamma_0^\pm\Sl q &= Vq, & \gamma_0^\pm\Dl\varphi &= \big(K\pm\tfrac12\big)\varphi,\\
\gamma_1^-\Sl q-\gamma_1^+\Sl q &= q, & \gamma_1^-\Dl\varphi &= \gamma_1^+\Dl\varphi.
\end{align*}
\end{lemma}

\begin{lemma}[Green's representation {\cite[Ch.~7]{McLean2000}, \cite[Ch.~2]{ColtonKress2019}}]\label{lem:green}
If $u\in H^1(\Om)$ solves $\Delta u+k^2u = 0$ in $\Om$, then $u = \Sl\gamma_1^-u-\Dl\gamma_0^-u$ in $\Om$.
\end{lemma}

\subsection{The integral equation}
Taking the interior trace in \cref{lem:green} and using \cref{lem:jumps} gives $\gamma_0u = V\gamma_1u-(K-\tfrac12)\gamma_0u$, i.e.,
\begin{equation}\label{eq:bie}
\tfrac12\varphi + K\varphi - Vq = 0 \quad\text{on }\partial\Om, \qquad \varphi := \gamma_0^-u,\quad q := \gamma_1^-u.
\end{equation}
For $u\in H^1(\Om)$ with $\Delta u+k^2u = 0$, the Cauchy data satisfy $\varphi\in\Hhalf(\partial\Om)$ and $q\in\Hmhalf(\partial\Om)$, see \cite[Ch.~4]{McLean2000}. For the junction problem, $\varphi$ vanishes on $\Gamma$, and $q$ on the ports is a function of $\varphi$. We therefore consider the set of admissible Cauchy data
\begin{equation}\label{eq:admissible}
\mathcal{X} := \Big\{(\varphi,q)\in\Hhalf(\partial\Om)\times\Hmhalf(\partial\Om):\
  \begin{aligned}[t]
    &\varphi|_\Gamma = 0,\quad q|_{\Sigma^+} = \Lam^+\varphi,\\
    &q|_{\Sigma^-} = \Lam^-\varphi-2\Lam^-\uinc\Big\}.
  \end{aligned}
\end{equation}
Since $\varphi|_\Gamma = 0$, the restrictions $\varphi|_{\Sigma^\pm}$ lie in $\Htilde(\Sigma^\pm)$, so the constraints are well defined. The free unknowns are $\varphi|_{\Sigma^\pm}\in\Htilde(\Sigma^\pm)$ and $q|_\Gamma\in\Hmhalf(\Gamma)$.

\begin{problem}[Boundary integral equation]\label{prob:bie}
Find $(\varphi,q)\in\mathcal X$ such that \eqref{eq:bie} holds in $\Hhalf(\partial\Om)$.
\end{problem}

\begin{lemma}[Equivalence {\cite[Ch.~3]{SauterSchwab2011}, \cite[Ch.~6]{Steinbach2008}}]\label{thm:equivalence}
Let \cref{ass:geometry,ass:k} hold.
\begin{enumerate}[label=(\roman*)]
\item If $u$ solves \cref{prob:junction}, then $(\gamma_0u,\gamma_1u)$ solves \cref{prob:bie}.
\item If $(\varphi,q)$ solves \cref{prob:bie}, then $u := \Sl q-\Dl\varphi$ solves \cref{prob:junction}, and $\gamma_0^-u = \varphi$, $\gamma_1^-u = q$.
\end{enumerate}
In particular, \cref{prob:bie} is uniquely solvable if and only if \cref{prob:junction} is, for every $k$ satisfying \cref{ass:k}.
\end{lemma}
Once $(\varphi,q)$ is known, the field in $\Om$ is $u = \Sl q-\Dl\varphi$, and the transmission requires only the modal coefficients $t_n = (\varphi,\theta_n^+)_{L^2(\Sigma^+)}$, $n\le N^+$, see \cref{def:transmission}.

\section{Discretization and neural network ansatz}\label{sec:discretization}

\subsection{Panel quadrature and collocation}\label{sec:quadrature}
Each of the four boundary parts $\Sigma^-,\Sigma^+,\Gamma_b,\Gamma_t$ is parametrized over $[0,1]$ by a piecewise smooth map $\gamma$ and decomposed into $P$ panels $[s_{l-1},s_{l}]$, $l=1,\dots,P$, of length $h = 1/P$ for $P\in\N$. On each panel we use the $m$-point Gauss--Legendre rule with nodes $\tau_j\in(-1,1)$ and weights $\omega_j$, $j=1,\dots,m$, and we collocate \eqref{eq:bie} at the points $y_i\in\partial\Om$, $i = 1,\dots,4P$, the images $\gamma(\bar s)$ of the midpoints $\bar s := \tfrac{s_{l-1}+s_{l}}{2}$ of the panels of all boundary parts. The midpoints are smooth boundary points, so the jump coefficient $\tfrac12$ in \eqref{eq:bie} is correct there; at the corners of $\Om$ it would have to be replaced by the interior angle divided by $2\pi$, see, e.g., \cite{SauterSchwab2011,Steinbach2008}. Let $Z_h\subset\partial\Om$ denote the set of all quadrature nodes $z = \gamma(t)$, $t = s_{l-1}+\tfrac h2(1+\tau_j)$, $l = 1,\dots,P$, $j = 1,\dots,m$, of all panels and boundary parts, with weights $\varpi_z := \tfrac h2\omega_j\abs{\gamma'(t)}$. The discrete residual reads
\begin{equation}\label{eq:discrete-residual}
\mathcal R_h(y_i) := \tfrac12\varphi(y_i) + \sum_{z\in Z_h\cap\Sigma^\pm}\partial_{\nu(z)}G(y_i,z)\,\varphi(z)\,\varpi_z - \sum_{z\in Z_h}G(y_i,z)\,q(z)\,\varpi_z ,
\end{equation}
i.e., the quadrature approximation of the left-hand side of \eqref{eq:bie} at $y_i$. Since $\varphi = 0$ on $\Gamma$, the double-layer sum only runs over the nodes on the ports, and $\tfrac12\varphi(y_i)$ vanishes for collocation points on the walls. For $x,y$ on the same port, the double layer kernel $\partial_{\nu(x)}G(y,x)$ vanishes: since $G(y,x)$ depends only on $\abs{x-y}$, its gradient with respect to $x$ is parallel to $x-y$, which is tangential to the straight port and hence orthogonal to $\nu(x)$. Therefore the double layer integral over the port containing the collocation point vanishes. The single layer kernel $G(x,y)$ has a logarithmic singularity at $x = y$. On the panel containing the collocation point, the Gauss rule does not resolve it, and the plain quadrature is only first-order consistent, with an error that does not decrease when $m$ is increased, see \cref{app:consistency}; on the neighbouring panels, the integrand is nearly singular. Unless stated otherwise, we therefore compute the integrals over panels close to the collocation point by product integration, see, e.g., \cite{Kress1991}, \cite[Ch.~12]{Kress2014}. Since $G(x,y_i) = -\tfrac1{2\pi}J_0(k\abs{x-y_i})\log\abs{x-y_i}$ plus a smooth function \cite[§10.8]{DLMF}, we write $\log\abs{x-y_i}$ in the reference coordinate $t\in[-1,1]$ of the source panel as $\log\abs{t-t_{y_i}}$ plus a smooth function, where $t_{y_i}$ is the position of $y_i$ in this coordinate, real on the same boundary part and complex otherwise, cf.\ \cite{HelsingOjala2008}. The logarithm is integrated exactly against the polynomial interpolant of the remaining factor at the Gauss nodes, the remainder by the Gauss rule. The correction acts on the panels within a few panel lengths of the collocation point and is switched off by a twice continuously differentiable cut-off, so that the discrete operators depend smoothly on the geometry. For the exact solution of a straight guide, it raises the observed consistency order from one to $m+1$, see \cref{tab:consistency}.

\subsection{Neural network ansatz}\label{sec:ansatz}
A fully connected network with $L_{\mathrm h}$ hidden layers of widths $n_1,\dots,n_{L_{\mathrm h}}$ and input dimension $n_0$ is the map $\mathcal N_\theta:\R^{n_0}\to\R^{2}$,
\[
\mathcal N_\theta(\boldsymbol\xi) := \mathbf W_{L_{\mathrm h}+1}\,\sigma\Big(\mathbf W_{L_{\mathrm h}}\,\sigma\big(\cdots\sigma(\mathbf W_1\boldsymbol\xi+\mathbf b_1)\cdots\big)+\mathbf b_{L_{\mathrm h}}\Big)+\mathbf b_{L_{\mathrm h}+1},
\]
with weight matrices $\mathbf W_l\in\R^{n_l\times n_{l-1}}$ ($n_{L_{\mathrm h}+1} := 2$), bias vectors $\mathbf b_l\in\R^{n_l}$, both collected in the parameter vector $\theta$, and the activation function $\sigma = \tanh$ applied componentwise, see, e.g., \cite{DoerflerElasmiLaufer2026}. We identify the output $\R^2$ with $\C$ by its real and imaginary part. The weights of the network are initialized by the uniform Glorot (Xavier) initialization \cite{GlorotBengio2010}, the biases by zero.

The free unknowns of \cref{prob:bie} are $\varphi|_{\Sigma^\pm}$ and $q|_\Gamma$. Each of the four boundary parts $s$ is parametrized by a map $\gamma_s:[0,1]\to\partial\Om$ and gets its own fully connected network $\psi_\theta^s:[0,1]\to\C$. We set
\[
\varphi_\theta\big(\gamma_s(t)\big) := 4t(1-t)\,\psi_\theta^s(t)\quad\text{on }\Sigma^\pm, \qquad
q_\theta\big(\gamma_s(t)\big) := \e^{\ii\lambda_1^-\gamma_{s,1}(t)}\,\psi_\theta^s(t)\quad\text{on }\Gamma_b,\Gamma_t,
\]
where $\gamma_{s,1}(t)$ is the first coordinate of $\gamma_s(t)$. Since the networks are smooth, $\varphi_\theta|_{\Sigma^\pm}$ is smooth and vanishes at the port endpoints, hence lies in $H^1_0(\Sigma^\pm)\subset\Htilde(\Sigma^\pm)$, and $q_\theta|_\Gamma\in L^2(\Gamma)\subset\Hmhalf(\Gamma)$, i.e., the free unknowns of the ansatz lie in the spaces of \cref{prob:bie}. The factor $4t(1-t)$ enforces $\varphi_\theta = 0$ at the port endpoints exactly, and the phase factor lets the wall networks represent the envelope of the flux relative to the incident mode, which varies much more slowly than the flux itself. The port fluxes are computed from the port traces by \eqref{eq:dtn}, truncated to $M^\pm\ge N^\pm$ modes, with the coefficients $(\varphi,\theta_n^\pm)$ evaluated by the panel quadrature. With additional inputs, $\psi_\theta^s(t;\mathbf d)$ or $\psi_\theta^s(t;\mathbf d,k)$, the same networks represent the data of a family of geometries with $n_{\mathrm d}\in\N$ shape parameters $\mathbf d\in\R^{n_{\mathrm d}}$ (\cref{sec:shape}) and wave numbers $k$.

By construction, the Dirichlet condition on the walls holds exactly, the port conditions hold up to the truncation of the DtN series, and the field obtained from $(\varphi_\theta,q_\theta)$ by Green's representation formula (\cref{lem:green}) satisfies the Helmholtz equation in $\Om$ exactly. The only equation left to the training is the integral equation \eqref{eq:bie}. PINNs, as in \cite{Laufer2023,DoerflerElasmiLaufer2026}, approximate the field in the whole domain and have to propagate the oscillatory solution through it during training. The boundary networks $\psi_\theta^s$, in contrast, only represent one-dimensional boundary data, and the incident wave enters through the right-hand side $-2\Lam^-\uinc$ of the port condition, in the spirit of the source-driven reformulation of \cite{DoerflerElasmiLaufer2026}.

For the approximate Cauchy data $(\varphi_\theta,q_\theta)$, the transmission and reflection coefficients $T_\theta$ and $R_\theta$ are computed by \cref{def:transmission} from the port traces $\varphi_\theta|_{\Sigma^\pm}$: $t_n$ and $r_n$ in \eqref{eq:coefficients} are replaced by the quadrature approximations of $(\varphi_\theta,\theta_n^+)_{L^2(\Sigma^+)}$ and $(\varphi_\theta,\theta_n^-)_{L^2(\Sigma^-)}-A\delta_{n1}$. The energy balance $R_\theta+T_\theta = 1$ of \cref{lem:energy} holds for exact solutions but not for arbitrary approximations, so a large defect $\abs{1-R_\theta-T_\theta}$ reveals an inaccurate solution. A small defect, however, does not imply a small error; for instance, $\varphi_\theta = 0$ on both ports gives $R_\theta = 1$ and $T_\theta = 0$.

\subsection{Self-adaptive training}
The network parameters are determined by minimizing the residuals \eqref{eq:discrete-residual} at all collocation points. A plain mean squared residual weights all collocation points equally, although the residuals are of different nature on the different boundary parts: on the ports, the unknowns are the traces, on the walls the fluxes, whose magnitude is larger by a factor of order $k$. For PINNs, such imbalances between the terms of the loss are known to slow down or stall the training \cite{WangYuPerdikaris2022,McClennyBragaNeto2023}. Self-adaptive weights \cite{McClennyBragaNeto2023} counteract this: they are trained together with the network and increase the weight of the collocation points at which the residual remains large, without manual tuning.

Let $\mathcal R_{h}^{s}\in\C^P$ collect the residuals \eqref{eq:discrete-residual} at the collocation points of the boundary part $s\in\{\Sigma^-,\Sigma^+,\Gamma_b,\Gamma_t\}$. Following \cite{McClennyBragaNeto2023}, we introduce weights $\zeta^{s,\Real},\zeta^{s,\Imag}\in\R_{\ge0}^P$ for each boundary part $s$, collect them in $\zeta := (\zeta^{s,\Real},\zeta^{s,\Imag})_s\in\R_{\ge0}^{8P}$, and solve the saddle point problem
\begin{equation}\label{eq:loss}
\min_\theta\max_{\zeta}\; \mathcal L(\theta,\zeta) := \sum_s\frac1P\sum_{i=1}^P\Big(\big(\zeta_i^{s,\Real}\Real \mathcal R_{h,i}^s\big)^2+\big(\zeta_i^{s,\Imag}\Imag \mathcal R_{h,i}^s\big)^2\Big)
\end{equation}
by simultaneous Adam steps \cite{KingmaBa2015}, descending in $\theta$ and ascending in $\zeta$. Since the derivatives of $\mathcal L$ with respect to nonnegative weights $\zeta_i^{s,\Real}$, $\zeta_i^{s,\Imag}$ are nonnegative, with equality only where the corresponding part of the residual vanishes, the weights grow at the collocation points with large residuals and act as pointwise penalty parameters.

\begin{remark}[Boundary element solution]\label{rem:direct}
For validation we also solve \cref{prob:bie} by a collocation BEM with piecewise constant elements for the direct formulation \eqref{eq:bie}, see, e.g., \cite{Atkinson1997}, \cite[Ch.~13]{Kress2014}. The free unknowns $\varphi|_{\Sigma^\pm}$ and $q|_\Gamma$ are approximated by constants on each panel, the port fluxes are eliminated by the truncated DtN operators with the coefficients evaluated by the panel quadrature, and \eqref{eq:bie} is collocated at the panel midpoints with the same quadrature as the BINN residual \eqref{eq:discrete-residual}. This yields a dense square linear system with $4P$ unknowns, which we solve by LU decomposition. We denote the transmission and reflection coefficients of the BEM solution by $T_h$ and $R_h$.
\end{remark}

\section{Shape parametrization and optimization}\label{sec:shape}

\subsection{NURBS walls}
The integral formulation requires only a description of $\partial\Om$. We parametrize each wall by a NURBS curve \cite{PieglTiller1997,HughesCottrellBazilevs2005}
\begin{equation}\label{eq:nurbs}
\gamma(t) = \frac{\sum_{i=0}^{I}\mathcal B_{i,p}(t)\,\eta_iP_i}{\sum_{i=0}^{I}\mathcal B_{i,p}(t)\,\eta_i}, \qquad t\in[0,1],
\end{equation}
with $I+1$ control points $P_0,\dots,P_I\in\R^2$, $I\ge p$, weights $\eta_i>0$, and B-spline basis functions $\mathcal B_{i,p}$ of degree $p\ge1$ on an open knot vector $(\xi_0,\dots,\xi_{I+p+1})$ with $\xi_0 = \dots = \xi_p = 0$, $\xi_{I+1} = \dots = \xi_{I+p+1} = 1$, and interior knots $0<\xi_{p+1}\le\dots\le\xi_I<1$. The corner control points are fixed at the port endpoints, e.g., $P_0 = (0,a^-)$ and $P_I = (L,a^+)$ for $\Gamma_b$. In contrast to \cite{Laufer2023}, no NURBS surface is needed for the interior.

\begin{lemma}[End tangents {\cite[Ch.~4]{PieglTiller1997}}]\label{lem:nurbs-tangent}
For the curve \eqref{eq:nurbs},
\[
\gamma'(0) = \frac{p}{\xi_{p+1}}\frac{\eta_1}{\eta_0}\,(P_1-P_0), \qquad
\gamma'(1) = \frac{p}{1-\xi_{I}}\frac{\eta_{I-1}}{\eta_I}\,(P_I-P_{I-1}).
\]
\end{lemma}

\begin{corollary}[$C^1$ coupling]\label{cor:c1}
Let $p\ge2$ and let $\gamma'(t)\neq0$ for all $t\in[0,1]$. If $P_1-P_0$ and $P_I-P_{I-1}$ are positive multiples of $e_1$ and all interior knots are simple, then the boundary of $\W$ along this wall, consisting of the straight guide walls and $\gamma([0,1])$, is a $C^1$ curve.
\end{corollary}
\begin{proof}
By \cref{lem:nurbs-tangent} and $\eta_i>0$, the unit tangent of $\gamma$ at both ends is $e_1$, which coincides with the tangent of the straight walls of $W^\pm$. In the interior, $\gamma$ is $C^{p-1}$ at simple knots and smooth between knots \cite[Ch.~4]{PieglTiller1997}, hence continuously differentiable with nonvanishing derivative.
\end{proof}
\Cref{cor:c1} generalizes \cite[Lemma~6]{Laufer2023} from NURBS surfaces to independent wall curves and allows ports of different heights and widths.

\subsection{The optimization problem}
Let $\mathbf d = (d_1,\dots,d_{n_{\mathrm d}})\in\R^{n_{\mathrm d}}$, $n_{\mathrm d}\in\N$, collect the design variables that determine the free control points of both walls, e.g., their displacements along fixed directions, and let $\mathcal P_{\mathrm{ad}}\subset\R^{n_{\mathrm d}}$ be the set of parameters for which the walls are simple, i.e., free of self-intersections, keep a minimal distance $\delta>0$ from each other, lie between the port planes $x_1 = 0$ and $x_1 = L$, and satisfy the conditions of \cref{cor:c1}. The condition on the port planes is needed because the DtN conditions are imposed on $\Sigma^\pm$, which must be cross-sections of the guides. Then \cref{ass:geometry} holds for all $\mathbf d\in\mathcal P_{\mathrm{ad}}$, and we consider
\begin{equation}\label{eq:optimization}
\max_{\mathbf d\in\mathcal P_{\mathrm{ad}}}\ J(\mathbf d) := \frac{1}{\abs{K}}\sum_{k\in K}T\big(u_k(\mathbf d)\big) - \alpha_{\mathrm b}\,\mathcal C(\mathbf d), \qquad \mathcal C(\mathbf d) := \sum_{\text{walls}}\int_{\Gamma}\kappa^2\,\dd s,
\end{equation}
where $K\subset(0,\infty)$ is a nonempty finite set of wave numbers that satisfy \cref{ass:k}, e.g., a single wave number or wave numbers sampled from a design band, $\abs K$ denotes its cardinality, $u_k(\mathbf d)$ solves \cref{prob:junction} in $\Om(\mathbf d)$ for the wave number $k\in K$, and $\mathcal C$, weighted by $\alpha_{\mathrm b}\ge0$, is the bending energy of the walls, $\kappa$ denoting the curvature. Since $R+T = 1$ (\cref{lem:energy}), maximizing the transmission is equivalent to minimizing the reflection. The bending energy is a classical regularization of curve and shape design problems \cite{DoerflerNuernberg2019} and it does not depend on the parametrization of the walls. In the computations, $\mathcal C$ is approximated by finite differences on a fine parameter grid. The constraint $\mathbf d\in\mathcal P_{\mathrm{ad}}$ is handled in two ways. First, the objective $J$ is replaced by $J-\alpha_\Pi\,\Pi$ with a weight $\alpha_\Pi>0$ and the penalty
\begin{multline*}
\Pi(\mathbf d) := \frac1{N_{\mathrm s}}\Big[\sum_{i,j=1}^{N_{\mathrm s}}\big(\delta-\abs{\gamma_b(t_i)-\gamma_t(t_j)}\big)_+^2
+ \sum_{\gamma\in\{\gamma_b,\gamma_t\}}\Big(\sum_{(i,j):\,s_{ij}\ge\delta}\big(\tfrac\delta2-\abs{\gamma(t_i)-\gamma(t_j)}\big)_+^2\\
+ \sum_{i=1}^{N_{\mathrm s}}\big[\big(-e_1\cdot\gamma(t_i)\big)_+^2+\big(e_1\cdot\gamma(t_i)-L\big)_+^2\big]\Big)\Big],
\end{multline*}
where $N_{\mathrm s}\in\N$ is the number of samples per wall, $\gamma_b$ and $\gamma_t$ are the parametrizations of the walls $\Gamma_b$ and $\Gamma_t$, $t_i := (i-1)/(N_{\mathrm s}-1)$, $s_{ij}$ is the arc length between $\gamma(t_i)$ and $\gamma(t_j)$ along the sampled wall, and $(z)_+ := \max\{z,0\}$. The three terms penalize walls that are closer than $\delta$ to each other, a wall that folds back onto itself, i.e., two of its points that are at least $\delta$ apart along the wall but closer than $\delta/2$ in space, and walls that leave the strip between the port planes. $\Pi$ is differentiable and vanishes if and only if these conditions hold at the sample points. Second, every shape that enters the computations, i.e., the sampled shapes and candidates of \cref{alg:shape} and the designs returned by the BEM-based optimization, is checked for these conditions on a finer sampling and for self-intersections of the walls, and discarded if inadmissible.

\begin{remark}[Broadband objective and regularization]\label{rem:broadband}
With a single wave number, $K = \{k\}$, the optimizer can reduce the reflection by tuning the walls such that waves reflected at different parts of the junction cancel at this particular $k$. Since this cancellation depends on the phase differences, i.e., on $k$, the transmission can be high at $k$ but drop at neighbouring wave numbers, even below that of the initial design. Averaging over several wave numbers of a band prevents such narrowband designs and favours designs that are robust with respect to the wave number. With sufficient design freedom, however, also a band objective can be met by walls with small oscillations whose reflections cancel; such walls are sensitive to perturbations and remote from the smooth transitions sought in practice, and the bending energy $\mathcal C$ penalizes them. The band must stay away from contain cut-off wave numbers $n\pi/w^\pm$, at which $\lambda_n^\pm = 0$ and \cref{ass:k} fails.
\end{remark}

\subsection{Discrete adjoint}
The BEM of \cref{rem:direct} yields a dense linear system $\mathbf A(\mathbf d)\mathbf u_h = \mathbf f_h(\mathbf d)$ for the vector $\mathbf u_h\in\C^{4P}$ of the panel values of $\varphi$ on the ports and of $q$ on the walls: the residuals \eqref{eq:discrete-residual} at the $4P$ collocation points, with the port fluxes given by the truncated DtN operators, are affine in $\mathbf u_h$. The matrix $\mathbf A$ and the right-hand side $\mathbf f_h$, which contains the incident wave, depend on $\mathbf d$ through the nodes, collocation points, normals, and weights of the quadrature. The modal coefficients $t_{n,h}$, $n\le N^+$, of the trace on $\Sigma^+$, computed by the panel quadrature, are linear in $\mathbf u_h$, $t_{n,h} = (\mathbf B\mathbf u_h)_n$, so that the discrete transmission is the Hermitian form $T_h(\mathbf d) = \mathbf u_h^H\mathbf M\mathbf u_h$ with $\mathbf M := \mathbf B^H\mathbf D\mathbf B$ and $\mathbf D := \mathrm{diag}\big(\lambda_n^+/(\lambda_1^-\abs A^2)\big)_{n\le N^+}$, see \cref{def:transmission}.

\begin{lemma}[Adjoint gradient {\cite{GilesPierce2000}}]\label{prop:adjoint}
Let $\mathbf A(\mathbf d)$ be invertible, and let $\mathbf A$ and $\mathbf f_h$ be continuously differentiable in $\mathbf d$. Let $\mathbf u_h = \mathbf A^{-1}\mathbf f_h$ and let $\boldsymbol\eta$ solve the adjoint system $\mathbf A^H\boldsymbol\eta = \mathbf M\mathbf u_h$. Then
\[
\partial_jT_h = 2\Real\Big(\boldsymbol\eta^H\big(\partial_j\mathbf f_h-(\partial_j\mathbf A)\,\mathbf u_h\big)\Big), \qquad j=1,\dots,n_{\mathrm d},
\]
where $\partial_j := \partial/\partial d_j$.
\end{lemma}

For the objective \eqref{eq:optimization} with $T$ replaced by $T_h$, \cref{prop:adjoint} is applied for each $k\in K$. In practice, we compute the gradient of the whole objective, including $\mathcal C$ and $\Pi$, by reverse-mode automatic differentiation through the geometry, the assembly of the kernel matrices, and the linear solve, which realizes the adjoint formula of \cref{prop:adjoint} without forming the matrices $\partial_j\mathbf A$ explicitly \cite{GriewankWalther2008}. The cost of the gradient is then one adjoint solve per wave number plus a small multiple of the cost of the assembly, independently of $n_{\mathrm d}$, whereas the approach of \cite{Ott:2015,Laufer2023} requires one auxiliary boundary value problem per design parameter.

\subsection{Parametric BINN and trust-region method}\label{sec:surrogate}
Differentiating a network trained for a single geometry with frozen weights does not yield the shape gradient: it neglects the change of the trained parameters $\theta^\ast(\mathbf d)$ with the shape, and for the BINN of \cref{sec:ansatz}, whose $T_\theta$ is computed from the trace on the fixed port $\Sigma^+$, the derivative even vanishes identically. The implicit function theorem \cite{KrantzParks2013}, applied to the optimality condition $\nabla_\theta\mathcal L = 0$ as for the parameters of trained models in \cite{Bengio2000}, would give $\tfrac{\dd\theta^\ast}{\dd\mathbf d} = -(\nabla^2_{\theta\theta}\mathcal L)^{-1}\nabla^2_{\theta\mathbf d}\mathcal L$. At a minimizer with vanishing residuals, however, $\nabla^2_{\theta\theta}\mathcal L = 2\,\mathbf J^\top\mathbf J$, with the Jacobian $\mathbf J$ of the $8P$ real residuals with respect to $\theta$, has rank at most $8P$, which is much smaller than the number of network parameters, and is not invertible. We therefore train a single parametric network $\psi_\theta(t;\mathbf d)$, which receives the shape parameters as additional inputs, on the integral equations of a set of shapes, as in \cite{SunSenguptaJuniper2023}. With fixed $\theta$, $\mathbf d\mapsto T_\theta(\mathbf d)$ is a differentiable surrogate of $\mathbf d\mapsto T(\mathbf d)$ near the training shapes. Its gradient approximates the shape gradient only as well as the network represents the dependence of the solution on $\mathbf d$, which the loss does not control, and maximizing the surrogate drives the optimizer towards shapes at which it overestimates the transmission. The surrogate is therefore only trusted near its training shapes, and its predictions are checked. This is the setting of trust-region methods \cite{ConnGouldToint2000}, \cite[Ch.~4]{NocedalWright2006}, which approximate the objective near the current iterate by a model, usually a quadratic Taylor model, and adapt the size of this region to the agreement between the predicted and the actual improvement; here, the network surrogate takes the role of the model.

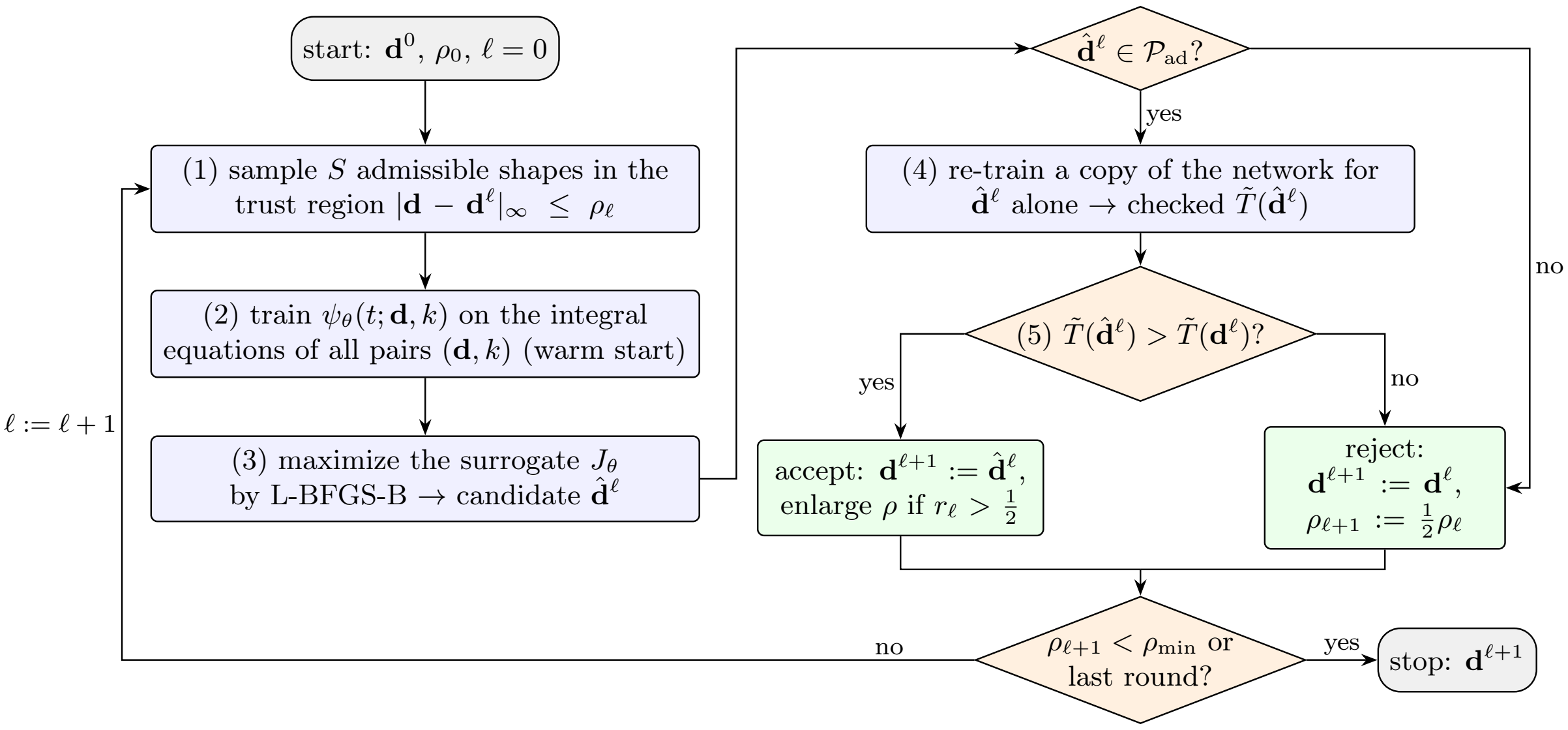
\begin{figure}[!t]
\centering
\resizebox{\linewidth}{!}{%
\begin{tikzpicture}[font=\footnotesize, >={Stealth[length=1.8mm]}, line width=0.5pt,
  stepbox/.style={draw, rounded corners=2pt, align=center, text width=5.8cm, fill=blue!6, minimum height=9mm},
  decision/.style={draw, diamond, aspect=2.6, align=center, inner sep=0.5pt, fill=orange!12},
  act/.style={draw, rounded corners=2pt, align=center, fill=green!8, minimum height=9mm},
  term/.style={draw, rounded corners=7pt, align=center, fill=black!6, minimum height=7mm},
  lab/.style={font=\scriptsize, inner sep=1.5pt}]
  \node[term] (start) at (0,0) {start: $\mathbf d^0$, $\rho_0$, $\ell = 0$};
  \node[stepbox] (s1) at (0,-1.55) {(1) sample $S$ admissible shapes in the\\ trust region $\abs{\mathbf d-\mathbf d^\ell}_\infty\le\rho_\ell$};
  \node[stepbox] (s2) at (0,-3.15) {(2) train $\psi_\theta(t;\mathbf d,k)$ on the integral\\ equations of all pairs $(\mathbf d,k)$ (warm start)};
  \node[stepbox] (s3) at (0,-4.75) {(3) maximize the surrogate $J_\theta$\\ by L-BFGS-B $\to$ candidate $\hat{\mathbf d}^\ell$};
  \node[decision] (adm) at (7.9,0) {$\hat{\mathbf d}^\ell\in\mathcal P_{\mathrm{ad}}$?};
  \node[stepbox] (s4) at (7.9,-1.55) {(4) re-train a copy of the network for\\ $\hat{\mathbf d}^\ell$ alone $\to$ checked $\tilde T(\hat{\mathbf d}^\ell)$};
  \node[decision] (imp) at (7.9,-3.15) {(5) $\tilde T(\hat{\mathbf d}^\ell)>\tilde T(\mathbf d^\ell)$?};
  \node[act, text width=2.9cm] (acc) at (5.25,-4.85) {accept: $\mathbf d^{\ell+1} := \hat{\mathbf d}^\ell$,\\ enlarge $\rho$ if $r_\ell>\tfrac12$};
  \node[act, text width=2.4cm] (rej) at (10.6,-4.85) {reject: $\mathbf d^{\ell+1} := \mathbf d^\ell$,\\ $\rho_{\ell+1} := \tfrac12\rho_\ell$};
  \coordinate (m) at (7.9,-5.75);
  \node[decision] (stop) at (7.9,-6.75) {$\rho_{\ell+1}<\rho_{\min}$ or\\ last round?};
  \node[term] (end) at (11.4,-6.75) {stop: $\mathbf d^{\ell+1}$};
  \draw[->] (start) -- (s1);
  \draw[->] (s1) -- (s2);
  \draw[->] (s2) -- (s3);
  \draw[->] (s3.east) -- ++(0.4,0) |- (adm.west);
  \draw[->] (adm) -- node[lab, right] {yes} (s4);
  \draw[->] (adm.east) -- (12.2,0) |- node[lab, pos=0.25, right] {no} (rej.east);
  \draw[->] (s4) -- (imp);
  \draw[->] (imp.west) -| node[lab, pos=0.75, left] {yes} (acc.north);
  \draw[->] (imp.east) -| node[lab, pos=0.75, right] {no} (rej.north);
  \draw (acc.south) |- (m);
  \draw (rej.south) |- (m);
  \draw[->] (m) -- (stop.north);
  \draw[->] (stop.east) -- node[lab, above] {yes} (end.west);
  \draw[->] (stop.west) -- node[lab, above, pos=0.1] {no} (-3.35,-6.75) |- node[lab, pos=0.25, left] {$\ell := \ell+1$} (s1.west);
\end{tikzpicture}%
}
\caption{Flow of the optimization with the parametric BINN (\cref{alg:shape}); the step numbers refer to the algorithm, and $r_\ell$ is the ratio of the checked to the predicted gain.}
\label{fig:optimization-flow}
\end{figure}

The resulting method is stated in \cref{alg:shape} and illustrated in \cref{fig:optimization-flow}.
\begin{algorithm}[Parametric BINN]\label{alg:shape}
Given $\mathbf d^0\in\mathcal P_{\mathrm{ad}}$, radii $0<\rho_{\min}<\rho_0\le\rho_{\max}$, and a sample size $S$, set $\ell = 0$ and repeat:
\begin{enumerate}
\item \emph{Sampling.} Generate $S-1$ parameters in $B_\ell\cap\mathcal P_{\mathrm{ad}}$, where $B_\ell := \{\mathbf d\in\R^{n_{\mathrm d}}: \abs{\mathbf d-\mathbf d^\ell}_\infty\le\rho_\ell\}$, by a scrambled Sobol sequence \cite{Sobol1967} and add $\mathbf d^\ell$.
\item \emph{Training.} Assemble the matrices of \eqref{eq:discrete-residual} for each sample and each $k\in K$, and train the parametric network $\psi_\theta(t;\mathbf d,k)$, warm-started from the previous round, by minimizing the mean squared residual over all pairs $(\mathbf d,k)$ (Adam on mini-batches, then the limited-memory variant (L-BFGS) of the Broyden--Fletcher--Goldfarb--Shanno (BFGS) method \cite{LiuNocedal1989}).
\item \emph{Surrogate optimization.} Compute a candidate $\hat{\mathbf d}^\ell\in\arg\max_{\mathbf d\in B_\ell}J_\theta(\mathbf d)$ by L-BFGS-B, the variant of L-BFGS for bound constraints \cite{ByrdEtAl1995}: the box $B_\ell$, intersected with the bounds of the design variables, is imposed as bound constraints, and the condition $\mathbf d\in\mathcal P_{\mathrm{ad}}$ by the penalty $\Pi$ of \cref{sec:shape}. Here $J_\theta$ is the objective \eqref{eq:optimization} with the transmissions $T_\theta(\mathbf d,k)$ evaluated from the network's trace on $\Sigma^+$, and its gradient with respect to $\mathbf d$ is obtained by automatic differentiation.
\item \emph{Check.} If $\hat{\mathbf d}^\ell\notin\mathcal P_{\mathrm{ad}}$, reject $\hat{\mathbf d}^\ell$. Otherwise re-train a copy of the network for the single shape $\hat{\mathbf d}^\ell$ and evaluate its band mean transmission $\tilde T(\hat{\mathbf d}^\ell)$; $\tilde T(\mathbf d^\ell)$ is known from the round in which $\mathbf d^\ell$ was accepted ($\tilde T(\mathbf d^0)$ is computed in the same way).
\item \emph{Update.} Let $\bar T_\theta(\mathbf d) := \abs K^{-1}\sum_{k\in K}T_\theta(\mathbf d,k)$ and
\[
r_\ell := \frac{\tilde T(\hat{\mathbf d}^\ell)-\tilde T(\mathbf d^\ell)}{\bar T_\theta(\hat{\mathbf d}^\ell)-\bar T_\theta(\mathbf d^\ell)}
\]
be the ratio of the checked to the predicted gain ($r_\ell := 0$ if the predicted gain is not positive). If $\tilde T(\hat{\mathbf d}^\ell)>\tilde T(\mathbf d^\ell)$, accept, $\mathbf d^{\ell+1} := \hat{\mathbf d}^\ell$, and set $\rho_{\ell+1} := \min\{\tfrac32\rho_\ell,\rho_{\max}\}$ if $r_\ell>\tfrac12$ and $\rho_{\ell+1} := \rho_\ell$ otherwise. Else reject, $\mathbf d^{\ell+1} := \mathbf d^\ell$, and set $\rho_{\ell+1} := \tfrac12\rho_\ell$. Stop if $\rho_{\ell+1}<\rho_{\min}$ or a maximal number of rounds is reached; otherwise set $\ell := \ell+1$.
\end{enumerate}
For a single wave number, $K = \{k\}$, the input $k$ is omitted.
\end{algorithm}

\subsection{Adjoint-based refinement}\label{sec:refinement}
Near a maximizer, the remaining improvements become small, and the parametric network may no longer represent the dependence of the solution on $\mathbf d$ accurately enough to resolve them, see \cref{sec:surrogate}. For a fixed shape, however, the shape gradient can be expressed by the solutions of the junction problem and of an adjoint problem on this shape, and both can be learned by BINNs for this shape alone.

\begin{lemma}[Shape derivative of the transmission {\cite{SokolowskiZolesio1992,DelfourZolesio2011}}]\label{lem:shape-derivative}
Under \cref{ass:geometry,ass:k}, assume that $k$ is not a trapped-mode wave number and that the walls are of class $C^{1,1}$. For a velocity field $\mathbf w\in C^{1,1}(\R^2;\R^2)$ that vanishes in a neighbourhood of $\overline{\Sigma^-}\cup\overline{\Sigma^+}$, the transmission coefficient of the junctions $\Om_\varepsilon := \{x+\varepsilon\mathbf w(x): x\in\Om\}$, $\varepsilon\in\R$, is differentiable at $\varepsilon = 0$, and its shape derivative in the direction $\mathbf w$ is
\[
\frac{\dd}{\dd\varepsilon}T(\Om_\varepsilon)\Big|_{\varepsilon=0} = \frac{2}{\lambda_1^-\abs A^2}\,\Real\int_\Gamma\partial_\nu u\,\partial_\nu u^{\mathrm a}\,(\mathbf w\cdot\nu)\dd s ,
\]
where $u$ is the solution of \cref{prob:junction} and the adjoint state $u^{\mathrm a}\in H^1_\Gamma(\Om)$ solves
\[
a(u^{\mathrm a},v) = \dual{f^{\mathrm a}}{v}_{\Sigma^+}\quad\text{for all }v\in H^1_\Gamma(\Om),\qquad f^{\mathrm a} := \sum_{n=1}^{N^+}\lambda_n^+\,\overline{t_n}\,\theta_n^+ ,
\]
with the modal coefficients $t_n$ of $u$ on $\Sigma^+$, see \cref{def:transmission}.
\end{lemma}

The lemma follows from the Hadamard formula for Dirichlet problems \cite{SokolowskiZolesio1992,DelfourZolesio2011}: the shape derivative $u'$ of $u$ satisfies the Helmholtz equation, $\partial_\nu u' = \Lam^\pm u'$ on $\Sigma^\pm$, and $u' = -\partial_\nu u\,(\mathbf w\cdot\nu)$ on $\Gamma$, and Green's second identity for $u'$ and $u^{\mathrm a}$, together with the symmetry $\int_{\Sigma^\pm}(\Lam^\pm v_1)\,v_2\dd s = \int_{\Sigma^\pm}v_1\,(\Lam^\pm v_2)\dd s$ of the DtN operators, gives the formula; for the transmitted energy in a waveguide junction, cf.\ \cite{Ott:2015}. The adjoint problem has the sesquilinear form of \cref{prob:junction} and is therefore uniquely solvable under the same conditions, see \cref{thm:wellposed}. Its port conditions read $\partial_\nu u^{\mathrm a} = \Lam^-u^{\mathrm a}$ on $\Sigma^-$ and $\partial_\nu u^{\mathrm a} = \Lam^+u^{\mathrm a}+f^{\mathrm a}$ on $\Sigma^+$, i.e., $u^{\mathrm a}$ is excited by a source on the right port instead of the incident wave. The NURBS walls of \cref{sec:shape} are of class $C^{1,1}$, and since the end and coupling control points are fixed, the velocity $\mathbf w_j$ of the walls for a change of $d_j$ vanishes near the ports.

The Cauchy data of $u^{\mathrm a}$ satisfy \eqref{eq:bie} with the port fluxes $q = \Lam^-\varphi$ on $\Sigma^-$ and $q = \Lam^+\varphi+f^{\mathrm a}$ on $\Sigma^+$. They are learned by the adjoint BINN, a BINN as in \cref{sec:ansatz} with the wall phase factor $\e^{-\ii\lambda_1^+(\gamma_{s,1}(t)-L)}$, since the adjoint wave travels from the right to the left port. The source $f^{\mathrm a}$ is computed from the forward BINN, i.e., the BINN for \cref{prob:junction} on the same shape. Inserting the wall fluxes of both networks and $\mathbf w = \mathbf w_j$ into \cref{lem:shape-derivative} and evaluating the integral by the panel quadrature, gives the derivative of $T$ with respect to $d_j$, $j = 1,\dots,n_{\mathrm d}$. At the wall nodes, which are images of fixed curve parameters, $\mathbf w_j$ is the derivative of the nodes with respect to $d_j$ and is obtained by automatic differentiation. The gradient thus requires one forward and one adjoint BINN for the current shape, and no linear system is solved. Learning the adjoint state by a second network was proposed for shape optimization with PINNs in \cite{WangYinZhangYang2024}; in the boundary integral formulation, it is governed by the same integral equation with a different port source.

\begin{figure}[!t]
\centering
\resizebox{\linewidth}{!}{%
\begin{tikzpicture}[font=\footnotesize, >={Stealth[length=1.8mm]}, line width=0.5pt,
  stepbox/.style={draw, rounded corners=2pt, align=center, text width=5.8cm, fill=blue!6, minimum height=9mm},
  decision/.style={draw, diamond, aspect=2.6, align=center, inner sep=0.5pt, fill=orange!12},
  act/.style={draw, rounded corners=2pt, align=center, fill=green!8, minimum height=9mm},
  term/.style={draw, rounded corners=7pt, align=center, fill=black!6, minimum height=7mm},
  lab/.style={font=\scriptsize, inner sep=1.5pt}]
  \node[term] (start) at (0,0) {start: $\mathbf d^0$ with forward BINN, $\rho_0$, $\ell = 0$};
  \node[stepbox] (s0) at (0,-1.75) {train the adjoint BINN for $\mathbf d^0$\\ $\to$ gradient $\mathbf g^0$, $\mathbf H_0 := (\abs{\mathbf g^0}_2/\rho_0)\,\mathbf I$};
  \node[stepbox] (s1) at (0,-3.7) {(1) maximize the model $\mathcal Q_\ell(\mathbf s)$ over $\abs{\mathbf s}_\infty\le\rho_\ell$\\ $\to$ step $\mathbf s^\ell$, candidate $\hat{\mathbf d}^\ell := \mathbf d^\ell+\mathbf s^\ell$};
  \node[stepbox] (s2) at (7.9,-1.75) {(2) re-train a copy of the forward BINN\\ for $\hat{\mathbf d}^\ell$ alone $\to$ $\tilde J(\hat{\mathbf d}^\ell)$};
  \node[decision] (imp) at (7.9,-3.7) {(3) $\tilde J(\hat{\mathbf d}^\ell)>\tilde J(\mathbf d^\ell)$?};
  \node[act, text width=5.3cm] (acc) at (4.4,-5.75) {accept: $\mathbf d^{\ell+1} := \hat{\mathbf d}^\ell$,\\ adjoint BINN (warm start) $\to\mathbf g^{\ell+1}$,\\ BFGS update of $\mathbf H$, adapt $\rho$ by $r_\ell$};
  \node[act, text width=3.9cm] (rej) at (11.1,-5.75) {reject: $\mathbf d^{\ell+1} := \mathbf d^\ell$,\\ $\rho_{\ell+1} := \tfrac12\min\{\rho_\ell,\abs{\mathbf s^\ell}_\infty\}$};
  \coordinate (m) at (7.9,-7.05);
  \node[decision] (stop) at (7.9,-8.1) {$\rho_{\ell+1}<\rho_{\min}$ or\\ last iteration?};
  \node[term] (end) at (11.8,-8.1) {stop: $\mathbf d^{\ell+1}$};
  \draw[->] (start) -- (s0);
  \draw[->] (s0) -- (s1);
  \draw[->] (s1.east) -- ++(0.4,0) |- (s2.west);
  \draw[->] (s2) -- (imp);
  \draw[->] (imp.west) -| node[lab, pos=0.75, left] {yes} (acc.north);
  \draw[->] (imp.east) -| node[lab, pos=0.75, right] {no} (rej.north);
  \draw (acc.south) |- (m);
  \draw (rej.south) |- (m);
  \draw[->] (m) -- (stop.north);
  \draw[->] (stop.east) -- node[lab, above] {yes} (end.west);
  \draw[->] (stop.west) -- node[lab, above, pos=0.1] {no} (-3.35,-8.1) |- node[lab, pos=0.25, left] {$\ell := \ell+1$} (s1.west);
\end{tikzpicture}%
}
\caption{Flow of the adjoint-based refinement (\cref{alg:refine}); the step numbers refer to the algorithm, and $r_\ell$ is the ratio of the actual to the predicted gain.}
\label{fig:refinement-flow}
\end{figure}
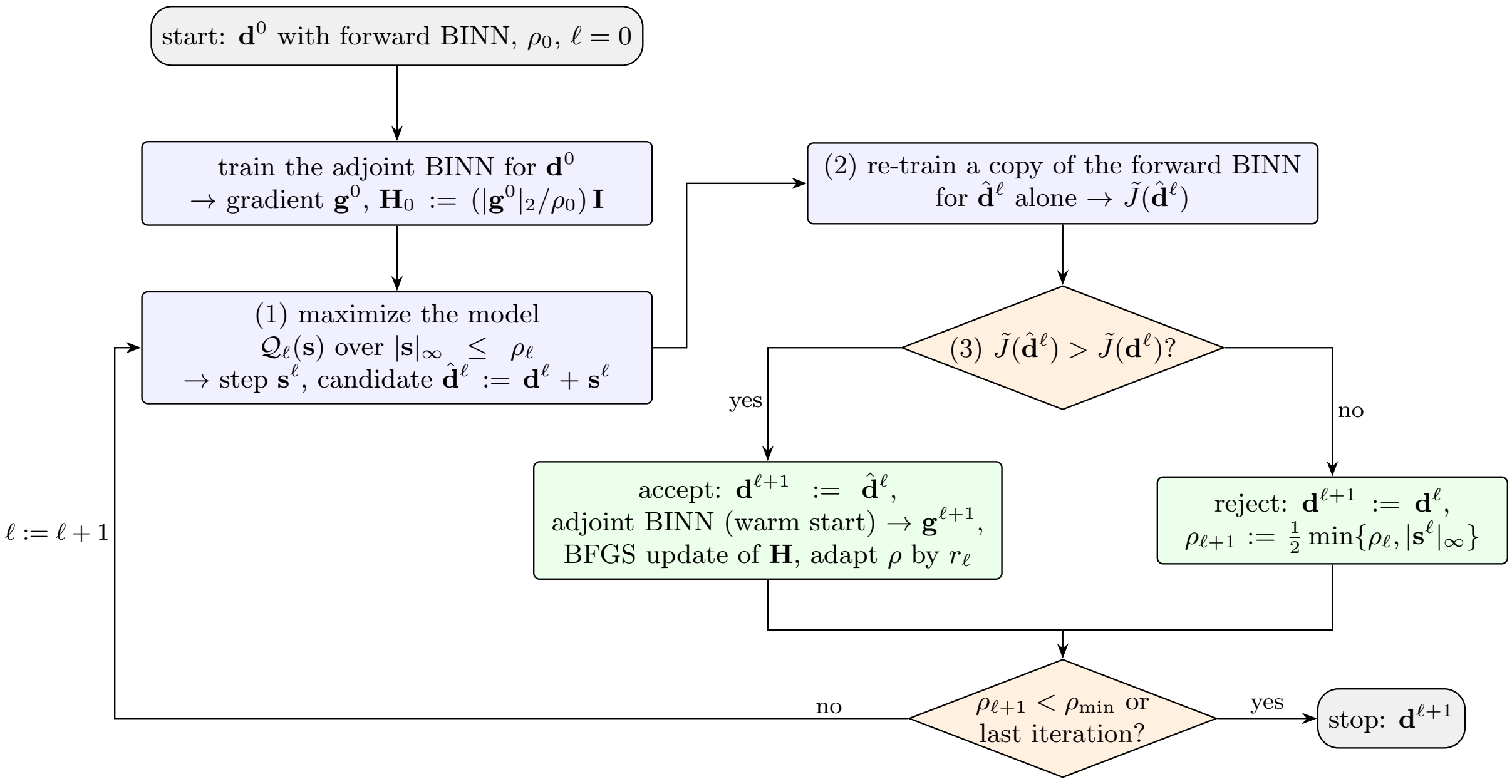

With these gradients, we refine the design of \cref{alg:shape} by a trust-region quasi-Newton method in the classical sense \cite{ConnGouldToint2000}, \cite[Chs.~4, 6]{NocedalWright2006}, see \cref{alg:refine,fig:refinement-flow}. It uses the objective $\tilde J(\mathbf d) := \tilde T(\mathbf d)-\alpha_{\mathrm b}\mathcal C(\mathbf d)-\alpha_\Pi\Pi(\mathbf d)$, where $\tilde T(\mathbf d)$ is the band mean of the transmission of the forward BINN for $\mathbf d$, and its gradient $\mathbf g(\mathbf d)$, which combines the adjoint BINN for $\tilde T$ with automatic differentiation of $\mathcal C$ and $\Pi$.

\begin{algorithm}[Adjoint-based refinement]\label{alg:refine}
Given $\mathbf d^0\in\mathcal P_{\mathrm{ad}}$ with its forward BINN (e.g., from \cref{alg:shape}) and radii $0<\rho_{\min}<\rho_0$, train the adjoint BINN for $\mathbf d^0$, set $\mathbf g^0 := \mathbf g(\mathbf d^0)$, $\mathbf H_0 := (\abs{\mathbf g^0}_2/\rho_0)\,\mathbf I$, and $\ell := 0$, and repeat:
\begin{enumerate}
\item \emph{Step.} Maximize the quadratic model $\mathcal Q_\ell(\mathbf s) := \mathbf g^\ell\cdot\mathbf s-\tfrac12\mathbf s^\top\mathbf H_\ell\mathbf s$ over $\abs{\mathbf s}_\infty\le\rho_\ell$, with $\mathbf d^\ell+\mathbf s$ within the bounds of the design variables, by L-BFGS-B. This gives the step $\mathbf s^\ell$ and the candidate $\hat{\mathbf d}^\ell := \mathbf d^\ell+\mathbf s^\ell$.
\item \emph{Evaluation.} Re-train a copy of the forward BINN of $\mathbf d^\ell$ for $\hat{\mathbf d}^\ell$ alone and evaluate $\tilde J(\hat{\mathbf d}^\ell)$.
\item \emph{Update.} If $\tilde J(\hat{\mathbf d}^\ell)>\tilde J(\mathbf d^\ell)$, accept, $\mathbf d^{\ell+1} := \hat{\mathbf d}^\ell$, train the adjoint BINN for $\mathbf d^{\ell+1}$, warm-started from the previous one, and set $\mathbf g^{\ell+1} := \mathbf g(\mathbf d^{\ell+1})$, $\mathbf y^\ell := \mathbf g^\ell-\mathbf g^{\ell+1}$, and, if $(\mathbf y^\ell)^\top\mathbf s^\ell>0$,
\[
\mathbf H_{\ell+1} := \mathbf H_\ell+\frac{\mathbf y^\ell(\mathbf y^\ell)^\top}{(\mathbf y^\ell)^\top\mathbf s^\ell}-\frac{\mathbf H_\ell\mathbf s^\ell(\mathbf s^\ell)^\top\mathbf H_\ell}{(\mathbf s^\ell)^\top\mathbf H_\ell\mathbf s^\ell}
\]
(BFGS update), otherwise $\mathbf H_{\ell+1} := \mathbf H_\ell$. Else reject and keep $\mathbf d^{\ell+1} := \mathbf d^\ell$, $\mathbf g^{\ell+1} := \mathbf g^\ell$, $\mathbf H_{\ell+1} := \mathbf H_\ell$. With the ratio $r_\ell := \big(\tilde J(\hat{\mathbf d}^\ell)-\tilde J(\mathbf d^\ell)\big)/\mathcal Q_\ell(\mathbf s^\ell)$ of the actual to the predicted gain, set
\[
\rho_{\ell+1} := \begin{cases} 2\rho_\ell & \text{if the step is accepted, } r_\ell>\tfrac34, \text{ and } \abs{\mathbf s^\ell}_\infty = \rho_\ell,\\ \rho_\ell & \text{if the step is accepted and } r_\ell>\tfrac14,\\ \tfrac12\min\{\rho_\ell,\abs{\mathbf s^\ell}_\infty\} & \text{otherwise.}\end{cases}
\]
Stop if $\rho_{\ell+1}<\rho_{\min}$ or a maximal number of iterations is reached; otherwise set $\ell := \ell+1$.
\end{enumerate}
\end{algorithm}
The matrix $\mathbf H_\ell$ approximates the negative Hessian of $J$ and remains positive definite under the condition $(\mathbf y^\ell)^\top\mathbf s^\ell>0$ \cite[Ch.~6]{NocedalWright2006}. Each iteration trains one forward BINN and, after an accepted step, one adjoint BINN, independently of $n_{\mathrm d}$. The constraint $\mathbf d\in\mathcal P_{\mathrm{ad}}$ enters \cref{alg:refine} through the penalty $\alpha_\Pi\Pi$ in $\tilde J$: a candidate outside $\mathcal P_{\mathrm{ad}}$ is evaluated and is accepted only if it increases $\tilde J$, so that the iterates may leave $\mathcal P_{\mathrm{ad}}$ temporarily, while the trust region limits the extent of such excursions. The final design is checked for admissibility as the shapes of \cref{alg:shape}.

\section{Numerical studies}\label{sec:numerics}

All computations use the open-source implementation accompanying this paper, written in PyTorch \cite{PaszkeEtAl2019} in double precision; the Hankel functions are evaluated by SciPy \cite{VirtanenEtAl2020} and differentiated analytically via $H_0^{(1)\prime} = -H_1^{(1)}$ and $H_1^{(1)\prime}(z) = H_0^{(1)}(z)-H_1^{(1)}(z)/z$, see \cite[§10.6]{DLMF}. The code is available at \url{https://github.com/melasmi8/binn.git}.

\subsection{Test geometries}\label{sec:geometries}
\begin{figure}[!htbp]
\centering
\begin{subfigure}[b]{0.48\linewidth}
\centering
\includegraphics[width=\linewidth]{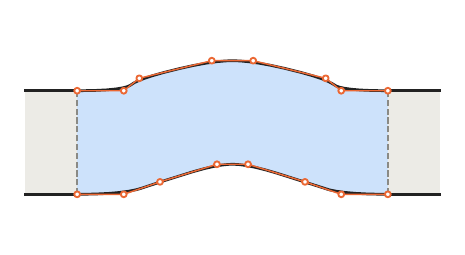}
\caption{\texttt{bend}: $w^-\to w^+ = 1\to1$, $L = 3$,\\ $N^-/N^+ = 3/3$, $T_h = 0.999$}\label{fig:ex-bend}
\end{subfigure}\hfill
\begin{subfigure}[b]{0.48\linewidth}
\centering
\includegraphics[width=\linewidth]{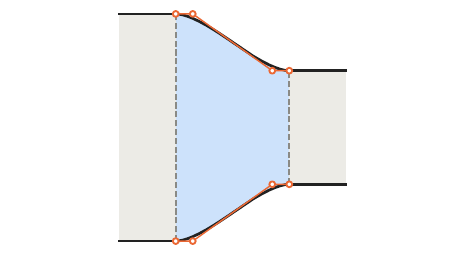}
\caption{\texttt{contraction}: $w^-\to w^+ = 2\to1$, $L = 1$,\\ $N^-/N^+ = 6/3$, $T_h = 0.982$}\label{fig:ex-contraction}
\end{subfigure}\par\medskip
\begin{subfigure}[b]{0.48\linewidth}
\centering
\includegraphics[width=\linewidth]{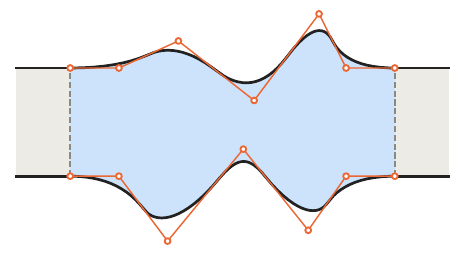}
\caption{\texttt{freeform}: $w^-\to w^+ = 1\to1$, $L = 3$,\\ $N^-/N^+ = 3/3$, $T_h = 0.769$}\label{fig:ex-freeform}
\end{subfigure}\hfill
\begin{subfigure}[b]{0.48\linewidth}
\centering
\includegraphics[width=\linewidth]{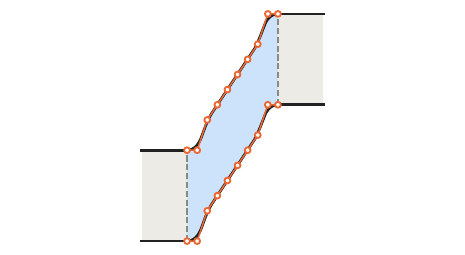}
\caption{\texttt{sbend}: $w^-\to w^+ = 1\to1$, $L = 1$,\\ $N^-/N^+ = 3/3$, $T_h = 0.347$}\label{fig:ex-sbend}
\end{subfigure}
\caption{The test geometries (junction blue, guides grey, NURBS control polygons orange) with the port widths $w^-\to w^+$, the junction length $L$, the numbers $N^-/N^+$ of propagating modes, and the total transmission $T_h$ of the BEM solution ($P = 200$), $k = 10$; the coordinates $x_1$ and $x_2$ are oriented as in \cref{fig:geometry}, with the origin at the lower corner of the left port (at its centre for the contraction).}
\label{fig:examples}
\end{figure}

\Cref{fig:examples} shows the four junctions used for the direct problem together with their parameters. In this and the next subsection, $k = 10$. The walls are NURBS curves of degree two on open uniform knot vectors with unit weights (one weight equal to two in \cref{fig:ex-freeform}); the end control points are the port corners, and the second and second-to-last control points lie at the port heights at a distance of $0.15L$ from the ports, which gives the $C^1$ coupling of \cref{cor:c1}. For the contraction, \cref{fig:ex-contraction}, these are the only control points. The bend, \cref{fig:ex-bend}, has four further control points per wall, placed symmetrically with respect to the line $x_1 = 1.5$, and the free-form junction, \cref{fig:ex-freeform}, three, which form bulges. The S-bend, \cref{fig:ex-sbend}, shifts a guide of width one by $1.5$ over the length $L = 1$, i.e., $a^- = 0$, $b^- = 1$, $a^+ = 1.5$, $b^+ = 2.5$. Each of its walls has six further control points on the straight line between its two port corners; together with the coupling points, they have equidistant $x_1$-coordinates. The DtN operators \eqref{eq:dtn} are truncated after $M^\pm = \max(N^-,N^+)+3$ modes, where $N^\pm$ denotes the number of propagating modes in the guides, see \eqref{eq:lambda}. As described in \cref{rem:direct}, we compute the reference solutions with the BEM solver; the resulting transmission coefficients $T_h$ ($P = 200$, $m = 2$, product integration) are given in \cref{fig:examples}. Accordingly, the bend and the contraction are nearly lossless, the free-form junction reflects a quarter of the incident energy, and the S-bend transmits only $35\%$. While smooth expansions and gradual bends transmit nearly all of the incident energy, smooth junctions that are short compared with the wavelength $2\pi/k\approx0.63$ may reflect strongly. This is the case for the S-bend, which shifts the guide by more than its own width over only about $1.5$ wavelengths.

\subsection{BINN for the direct problem}\label{sec:numerics-forward}
For each test geometry we train the boundary network ansatz of \cref{sec:ansatz} with one fully connected network with three hidden layers of 40 neurons and $\tanh$ activation per boundary part. The residual \eqref{eq:discrete-residual} is collocated with $P = 200$ panels per boundary part, $m = 2$ Gauss points, and product integration for the near-singular and singular integrals, and the DtN operators are truncated as in \cref{sec:geometries}. We minimize the self-adaptive loss \eqref{eq:loss} with Adam, learning rate $10^{-3}\cdot0.9^{\,\text{step}/1000}$, for at most $2\cdot10^4$ steps, stopping earlier when the relative standard deviation of $T_\theta$ over the last $10^3$ steps falls below $10^{-3}$. Then the self-adaptive weights are frozen and the network is refined by L-BFGS with a strong Wolfe line search, see \cite[Chs.~3, 7]{NocedalWright2006}, until the loss stagnates (relative change below $10^{-4}$ over ten outer steps, at most 200 outer steps).

\begin{figure}[!htbp]
\centering
\begin{subfigure}[t]{0.49\linewidth}
\centering
\includegraphics[width=\linewidth]{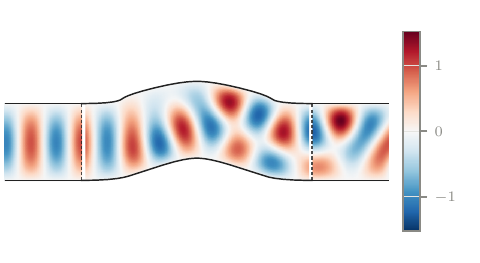}
\caption{\texttt{bend}: $\Real u_\theta$}\label{fig:fw-bend-re}
\end{subfigure}\hfill
\begin{subfigure}[t]{0.49\linewidth}
\centering
\includegraphics[width=\linewidth]{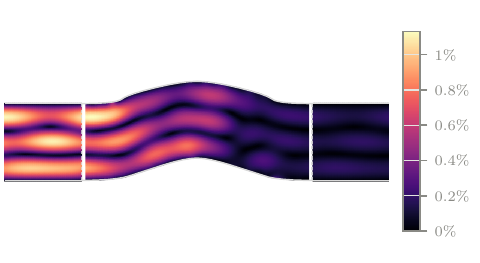}
\caption{\texttt{bend}: $\abs{u_\theta-u_h}/\max\abs{u_h}$}\label{fig:fw-bend-err}
\end{subfigure}\par\medskip
\begin{subfigure}[t]{0.49\linewidth}
\centering
\includegraphics[width=\linewidth]{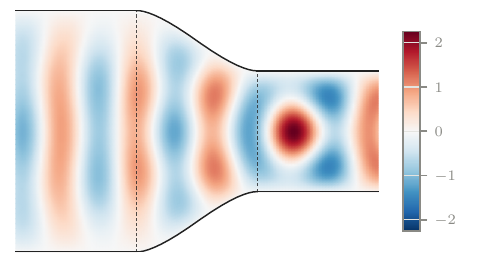}
\caption{\texttt{contraction}: $\Real u_\theta$}\label{fig:fw-contraction-re}
\end{subfigure}\hfill
\begin{subfigure}[t]{0.49\linewidth}
\centering
\includegraphics[width=\linewidth]{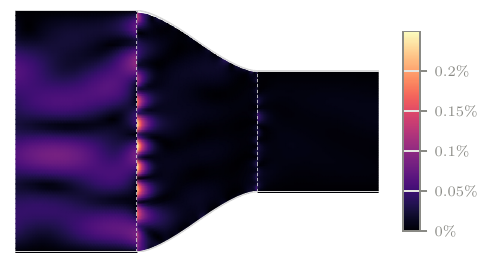}
\caption{\texttt{contraction}: $\abs{u_\theta-u_h}/\max\abs{u_h}$}\label{fig:fw-contraction-err}
\end{subfigure}\par\medskip
\begin{subfigure}[t]{0.49\linewidth}
\centering
\includegraphics[width=\linewidth]{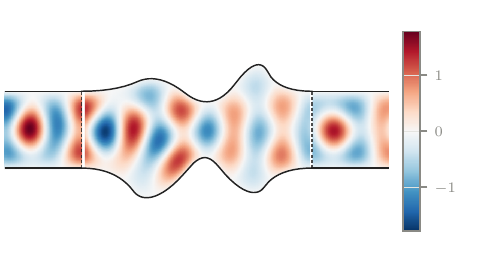}
\caption{\texttt{freeform}: $\Real u_\theta$}\label{fig:fw-freeform-re}
\end{subfigure}\hfill
\begin{subfigure}[t]{0.49\linewidth}
\centering
\includegraphics[width=\linewidth]{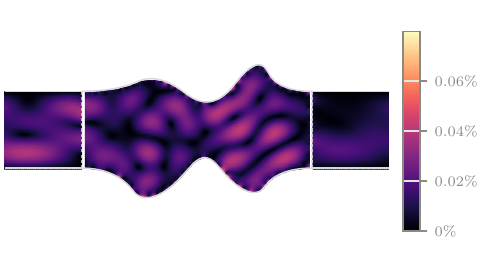}
\caption{\texttt{freeform}: $\abs{u_\theta-u_h}/\max\abs{u_h}$}\label{fig:fw-freeform-err}
\end{subfigure}\par\medskip
\begin{subfigure}[t]{0.49\linewidth}
\centering
\includegraphics[width=\linewidth]{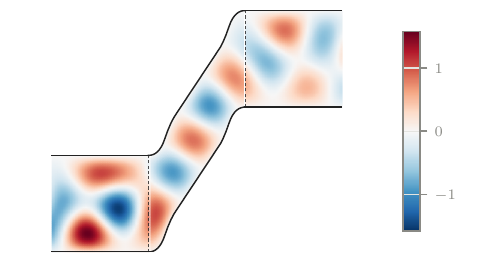}
\caption{\texttt{sbend}: $\Real u_\theta$}\label{fig:fw-sbend-re}
\end{subfigure}\hfill
\begin{subfigure}[t]{0.49\linewidth}
\centering
\includegraphics[width=\linewidth]{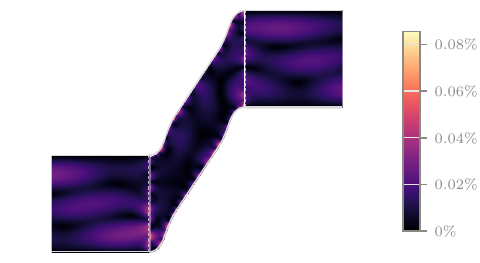}
\caption{\texttt{sbend}: $\abs{u_\theta-u_h}/\max\abs{u_h}$}\label{fig:fw-sbend-err}
\end{subfigure}\par\medskip
\caption{BINN for the direct problem, $k = 10$: real part of the field $u_\theta$ of the BINN (left) and its deviation $\abs{u_\theta-u_h}$ from the field $u_h$ of the BEM, relative to the maximum of $\abs{u_h}$ over the plotted region and in percent (right), for the four test geometries of \cref{fig:examples}. The fields in the junction are computed from the boundary data by the representation formula, those in the guides by the modal series of the port coefficients.}
\label{fig:forward}
\end{figure}

\Cref{tab:forward} compares the results with the BEM solution of \cref{rem:direct} for the same discretization; the difference therefore measures the training error. The transmission agrees to $3\cdot10^{-4}$ or better for all geometries. The relative $L^2$ difference of the fields in the junction, evaluated by the representation formula on a grid of $200\times60$ points, lies between $4.1\cdot10^{-4}$ and $8.2\cdot10^{-4}$ for the contraction, the free-form junction, and the S-bend, and is $8.2\cdot10^{-3}$ for the bend, whose transmission is nevertheless reproduced to $7\cdot10^{-6}$. In particular, the BINN reproduces the low transmission of the strongly reflecting S-bend. \Cref{fig:forward} shows the real part of the BINN fields and their deviation from the BEM fields for the four geometries. In the junction, the fields are computed from the boundary data by Green's representation formula (\cref{lem:green}), in the guides by the modal series of the port traces (\cref{prop:truncation}). The deviations are largest near the ports and, for the bend, in the small reflected wave in the left guide.

\begin{table}[ht]
\centering
\begin{tabular}{lcccrr}
\toprule
geometry & $M^\pm$ & $T_\theta$ & $T_h$ & $\abs{T_\theta-T_h}$ & $\nrm{u_\theta-u_h}/\nrm{u_h}$\\
\midrule
\texttt{bend} & 6 & 0.9993 & 0.9993 & $7.0\cdot10^{-6}$ & $8.2\cdot10^{-3}$\\
\texttt{contraction} & 9 & 0.9822 & 0.9820 & $1.4\cdot10^{-4}$ & $8.2\cdot10^{-4}$\\
\texttt{freeform} & 6 & 0.7690 & 0.7693 & $2.8\cdot10^{-4}$ & $5.3\cdot10^{-4}$\\
\texttt{sbend} & 6 & 0.3468 & 0.3466 & $1.9\cdot10^{-4}$ & $4.1\cdot10^{-4}$\\
\bottomrule
\end{tabular}
\caption{BINN for the direct problem: number of port modes $M^\pm$, transmission $T_\theta$ of the BINN and $T_h$ of the BEM solution (\cref{rem:direct}) for the same discretization, their difference, and the relative $L^2$ difference of the fields $u_\theta$ and $u_h$ in the junction.}
\label{tab:forward}
\end{table}

\subsection{Shape optimization}\label{sec:numerics-opt}
We apply \cref{alg:shape}, followed by \cref{alg:refine}, to the S-bend of \cref{fig:ex-sbend}, the junction with the lowest transmission among the four test junctions.

\begin{figure}[!thb]
\centering
\begin{subfigure}[b]{0.32\linewidth}
\centering
\includegraphics[width=\linewidth]{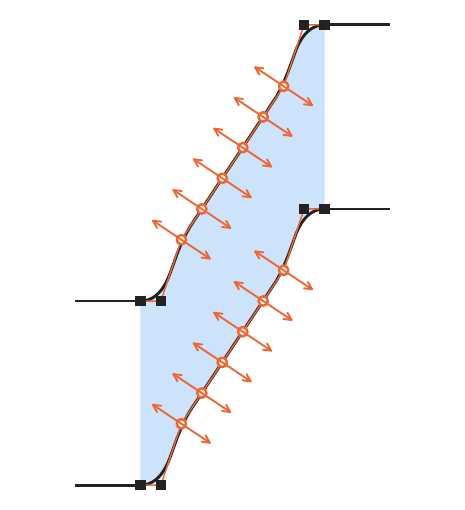}
\caption{fixed and free control points}\label{fig:opt-param}
\end{subfigure}\hspace{0.06\linewidth}
\begin{subfigure}[b]{0.32\linewidth}
\centering
\includegraphics[width=\linewidth]{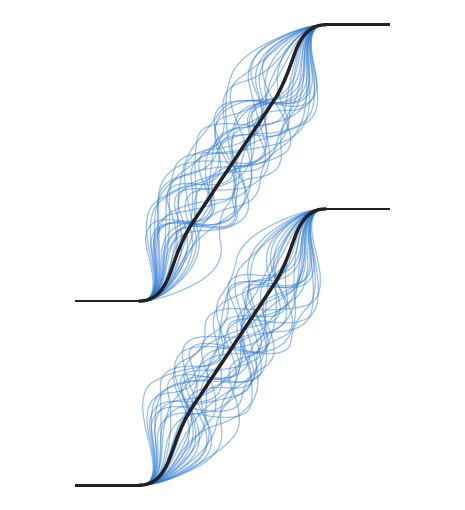}
\caption{sampled shapes}\label{fig:opt-pool}
\end{subfigure}
\caption{Design parametrization and shape sampling for the S-bend. (a) The end control points and their neighbours are fixed (squares), which preserves the $C^1$ coupling; the free control points (circles) move normal to the straight line between the port corners. (b) A pool of $S = 32$ shapes sampled in a trust region of radius $0.3$ around the current design (black), on whose integral equations the parametric network is trained in step (2) of \cref{alg:shape}.}
\label{fig:optimization}
\end{figure}

\emph{Design.} Each wall is a NURBS curve of degree two with unit weights and ten control points: the port corners, the two $C^1$ coupling points of \cref{cor:c1}, and six free control points, which move along the normal of the straight line between the port corners of the wall, see \cref{fig:opt-param}. In the initial design, the coupling points and the free points have equidistant $x_1$-coordinates, and the free points lie on the straight lines. Normal displacements describe directly how the walls curve outward along the bend. Together, $n_{\mathrm d} = 12$; each displacement is bounded by $0.75$, and the minimal distance in $\mathcal P_{\mathrm{ad}}$ is $\delta = 0.3$. The penalty $\Pi$ of \cref{sec:shape} uses $N_{\mathrm s} = 200$ samples per wall and the weight $\alpha_\Pi = 100$; the admissibility check uses $N_{\mathrm s} = 400$.

\emph{Objective.} We maximize the mean transmission over $K = \{9.6, 10.2, 10.8\}$, which lies between the cut-offs $3\pi\approx9.42$ and $7\pi/2\approx11.0$, so that three modes propagate in both guides on the whole band, with the bending-energy weight $\alpha_{\mathrm b} = 3\cdot10^{-3}$ in \eqref{eq:optimization}; its role is illustrated in \cref{app:regularization}.

\emph{Network and training.} The parametric network consists of one network with four hidden layers of 64 neurons per boundary part, which receives the curve parameter, the normalized design variables, and the normalized wave number. In each round, $S = 32$ new shapes are sampled; shapes of earlier rounds inside the current trust region are kept, up to 64 in total, and each shape enters the training with the three wave numbers of $K$. The network is trained for 2000 Adam steps on mini-batches of eight shape--wave-number pairs and then by at most 50 L-BFGS steps, with $P = 80$ panels per boundary part and $m = 2$. The surrogate optimization additionally penalizes the energy defect $(1-R_\theta-T_\theta)^2$ of the network prediction with weight 100, which keeps the candidates in regions where the network is physically consistent. Candidates are checked by 600 Adam and at most 30 L-BFGS steps for the single shape. The radii are $\rho_0 = 0.3$, $\rho_{\max} = 1$, and $\rho_{\min} = 0.01$, and we perform at most 15 rounds.

\emph{Refinement.} \Cref{alg:refine} starts from the final design of \cref{alg:shape} and its re-trained network. The forward and the adjoint BINN have the architecture of the parametric network, with the design variables fixed to the current shape. The forward BINNs of the candidates are re-trained as the checks of \cref{alg:shape}. The adjoint BINN is trained for 5000 Adam steps and at most 100 L-BFGS steps at the start and, warm-started, for 1500 Adam steps and at most 100 L-BFGS steps after each accepted step. We use $\rho_0 = 0.03$ and $\rho_{\min} = 10^{-3}$ and perform at most 50 iterations. Started from the initial design, \cref{alg:refine} uses $\rho_0 = 0.1$ and at most 100 iterations; the forward BINN of the initial design is trained for 5000 Adam steps and at most 100 L-BFGS steps, and every forward and adjoint BINN is trained further until the mean squared residual is below $10^{-6}$ or a maximal number of steps is reached.

\emph{Benchmark.} The same problem is solved by L-BFGS-B with the BEM solver of \cref{rem:direct} ($P = 100$) and the adjoint gradients of \cref{prop:adjoint}. All designs are evaluated afterwards by the BEM solver with $P = 200$; the BEM solver is not used inside \cref{alg:shape,alg:refine}.

\begin{table}[ht]
\centering
\begin{tabular}{lccccc}
\toprule
design & $T(9.6)$ & $T(10.2)$ & $T(10.8)$ & mean $T$ & $\mathcal C$\\
\midrule
initial & 0.387 & 0.334 & 0.309 & 0.3434 & 30\\
BINN, \cref{alg:shape} & 0.977 & 0.996 & 0.994 & 0.9890 & 27\\
BINN, \cref{alg:shape,alg:refine} & 0.993 & 0.998 & 0.998 & 0.9963 & 26\\
BINN, \cref{alg:refine} alone & 0.994 & 0.997 & 0.998 & 0.9965 & 26\\
BEM solver + adjoint & 0.993 & 0.998 & 0.998 & 0.9962 & 26\\
\bottomrule
\end{tabular}
\caption{Shape optimization of the S-bend: transmission at the wave numbers of the band, band mean of the transmission, and bending energy $\mathcal C$ of the walls, all evaluated by the BEM solver with $P = 200$ panels; by \cref{lem:energy}, the band mean of the reflection is one minus that of the transmission. Rows 2--5: BINN-based optimization by \cref{alg:shape}, refined by \cref{alg:refine}, \cref{alg:refine} started from the initial design, and benchmark with the BEM solver and adjoint gradients (\cref{prop:adjoint}).}
\label{tab:sbend}
\end{table}
\begin{figure}[!htbp]
\centering
\includegraphics[width=0.3\linewidth]{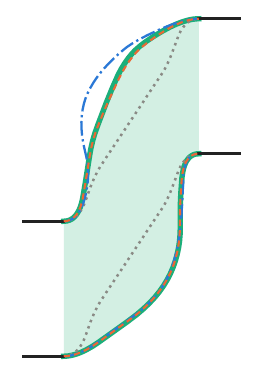}
\caption{Walls of the S-bend: initial design (grey, dotted), BINN-based design after \cref{alg:shape} (blue, dash-dotted) and after \cref{alg:refine} (green, wide, junction shaded), and benchmark with the BEM solver and adjoint gradients (orange, dashed), all optimized for the band $K = \{9.6, 10.2, 10.8\}$.}
\label{fig:sbend-walls}
\end{figure}
\begin{figure}[!htbp]
\centering
\begin{subfigure}[b]{0.48\linewidth}
\centering
\includegraphics[width=\linewidth]{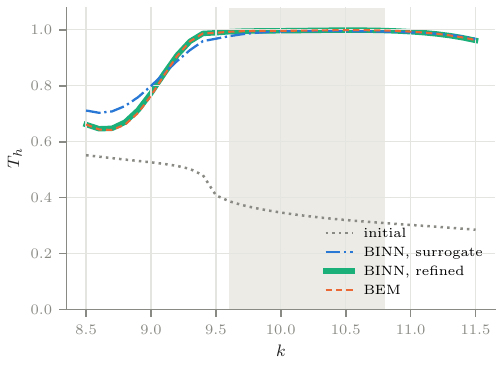}
\caption{transmission $T_h(k)$}\label{fig:sbend-T}
\end{subfigure}\hfill
\begin{subfigure}[b]{0.48\linewidth}
\centering
\includegraphics[width=\linewidth]{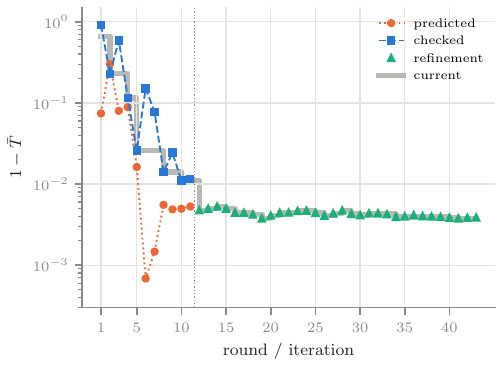}
\caption{rounds and iterations}\label{fig:sbend-rounds}
\end{subfigure}
\caption{Shape optimization of the S-bend, band $K = \{9.6, 10.2, 10.8\}$. (a) Transmission $T_h(k)$ of the four designs of \cref{fig:sbend-walls} on $[8.5,11.5]$: initial, BINN-based after \cref{alg:shape} (surrogate) and after \cref{alg:refine} (refined), and benchmark (BEM); all curves are computed with the BEM solver ($P = 100$) after the optimization, the networks are trained only at the wave numbers of the band $K$ (shaded). (b) $1-\bar T$ with the band mean $\bar T$ of the transmission, which equals the band mean of the reflection up to the energy defect of the networks: candidates of \cref{alg:shape} as predicted by the network trained on the shape pool and as checked, per round, candidates of \cref{alg:refine} (refinement), per iteration (right of the dotted line), and current design. \Cref{alg:refine} accepts steps by the objective $J$, so that $\bar T$ of the current design may decrease slightly.}
\label{fig:sbend}
\end{figure}
\begin{figure}[!htbp]
\centering
\begin{subfigure}[t]{0.49\linewidth}
\centering
\includegraphics[width=\linewidth]{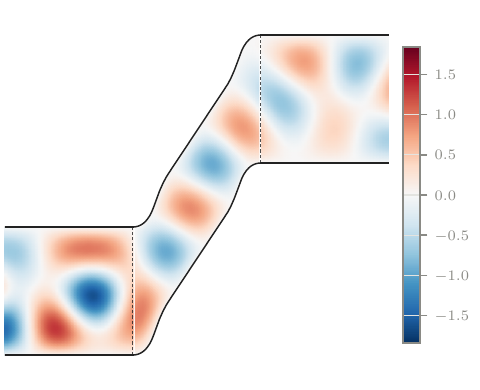}
\caption{initial design: $T_\theta = 0.331$}\label{fig:sbendfields-initial}
\end{subfigure}\hfill
\begin{subfigure}[t]{0.49\linewidth}
\centering
\includegraphics[width=\linewidth]{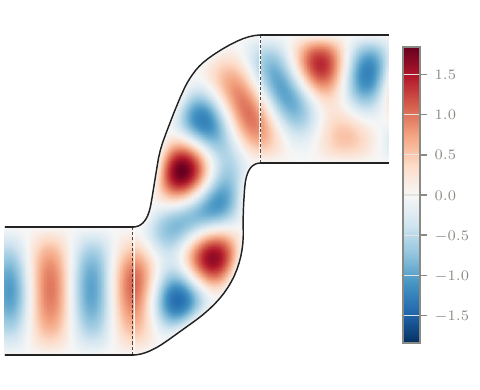}
\caption{refined BINN-based design: $T_\theta = 0.998$}\label{fig:sbendfields-optimized}
\end{subfigure}
\caption{Real part of the field $u_\theta$ in the initial S-bend and in the BINN-based design refined by \cref{alg:refine}, with the adjoining guides, at the band centre $k = 10.2$, computed from the boundary data of the forward BINN for each shape; common colour scale. The relative $L^2$ difference to the field of the BEM solution with the same discretization ($P = 80$) in the junction is $5.1\cdot10^{-3}$ (initial) and $5.4\cdot10^{-4}$ (refined).}
\label{fig:sbendfields}
\end{figure}

\Cref{tab:sbend} and \cref{fig:sbend-walls,fig:sbend} summarize the results. \Cref{alg:shape} stops after eleven rounds, five of them accepted, when the trust-region radius drops below its minimum. It raises the band mean of the transmission from $0.343$ to $0.989$; the BEM solver gives $0.9890$ for the final design, in agreement with the BINN check to $10^{-4}$. \Cref{fig:sbend-rounds} compares, for each round, the band mean of the transmission of the candidate predicted by the network trained on the shape pool with the value obtained by the check. In the first rounds, the network overestimates the transmission of its candidates considerably; in the first round, it predicts $0.93$, whereas the check gives $0.08$. The check rejects such candidates: each of the six rejected candidates would have lowered the band mean of the current design. From round eight on, after the trust region has contracted, prediction and check agree to $2\cdot10^{-2}$, and the last two accepted rounds improve the design by $1.2\cdot10^{-2}$ and $3\cdot10^{-3}$. The remaining improvements are thus smaller than the discrepancies between prediction and check, and the parametric network cannot resolve them; its accuracy in and outside the last trust region is examined in \cref{app:surrogate}.

\Cref{alg:refine} continues from this design. At its start, the gradient of the band mean of the transmission obtained from the forward and the adjoint BINN agrees with that of the BEM solution with the same discretization ($P = 80$): the cosine of the angle between the two gradients is $1.0000$, and their lengths differ by $1\%$. The gradient of the parametric network, in contrast, has the cosine $0.31$ and twice the length. The first iteration raises the band mean of the transmission to $0.995$. The following ones mainly increase the objective $J$, from $0.910$ to $0.918$, during which the band mean of the transmission varies between $0.995$ and $0.996$: they move the upper wall along a direction in which $J$ changes only slowly, so that many short steps are needed. Once the remaining gains of $J$ drop to $10^{-4}$ and below, i.e., to the accuracy of the forward BINN, steps are also rejected, and the trust-region radius falls below $\rho_{\min}$ after 32 iterations, 27 of them accepted. The norm of the gradient of $J$ has then decreased from $0.34$ to $8\cdot10^{-3}$. For the final design, the forward BINN gives the band mean $0.9962$ and the BEM solver $0.9963$, compared with $0.9962$ for the benchmark.

The optimized designs are smooth and have the same form, see \cref{fig:sbend-walls}: the lower wall follows the bottom of the left guide almost up to the right port before it turns upward, and the upper wall rises immediately behind the left port, i.e., each wall bulges outward at the bend at which it is the outer wall. After \cref{alg:shape}, the upper wall bulges further outward than that of the benchmark. After \cref{alg:refine}, the design coincides with the benchmark: the design variables differ by at most $0.02$, and the band means of the transmission and the objective agree to $10^{-4}$. The bending energy $\mathcal C$ of \eqref{eq:optimization}, summed over both walls, is $27$ after \cref{alg:shape} and $26$ after \cref{alg:refine} and for the benchmark, see \cref{tab:sbend}, and thus even below the value $30$ of the initial design, whose curvature is concentrated near the ports.

Although the objective involves only the three wave numbers of the band, the transmission of the optimized designs is high on the whole band and beyond it, see \cref{fig:sbend-T}; it drops only below the cut-off $3\pi$, below which the third mode does not propagate. A high transmission does not mean, however, that the wave passes the junction unchanged. The incident wave is the first mode of the left guide, whereas the optimized junction distributes the transmitted energy over the three propagating modes of the right guide: at $k = 10.2$, the BEM solver gives $T_1 = 0.52$, $T_2 = 0.41$, and $T_3 = 0.06$ for the refined BINN-based design, see \cref{def:transmission}. Maximizing $T_1$ instead of $T$ would additionally suppress this conversion into higher modes.

\Cref{fig:sbendfields} shows the fields of the initial and of the refined BINN-based design at the centre of the band. In the left guide of the initial junction, the incident wave interferes with the reflected wave, which also contains the higher modes; the field shows an irregular pattern with amplitudes up to $1.6$. In the optimized junction, the left guide carries the regular wave fronts of the first mode with unit amplitude, i.e., practically only the incident wave.

\begin{remark}[Combination of the two algorithms]\label{rem:combination}
\Cref{alg:refine} uses values and gradients of a forward and an adjoint BINN trained for the current shape only and thus has the accuracy of a BINN for a single shape, see \cref{sec:numerics-forward}; for the S-bend, it reaches essentially the same design when started from the initial design, see \cref{tab:sbend}. As any local gradient-based method, however, it may stall at a poor stationary point when started far from the optimum, and each of its steps requires a forward and an adjoint BINN for a new shape. \Cref{alg:shape} explores the design space non-locally: since the parametric BINN is trained on shapes sampled over the whole trust region, its steps follow the behaviour of the objective over the region rather than its gradient at the current design, but its accuracy limits how close it gets to the optimum, see \cref{app:surrogate}. We therefore combine both: \cref{alg:shape} brings the design close to a good optimum, and \cref{alg:refine} refines it with small steps to the accuracy of the forward BINN.
\end{remark}

\section{Summary and outlook}\label{sec:conclusions}

We considered the scattering of a guided mode at a two-dimensional waveguide junction and the optimization of its shape for maximal transmission. With exact DtN port conditions, the problem was formulated as a boundary integral equation on the boundary of the junction, whose walls were parametrized by NURBS curves and whose Cauchy data were learned by a BINN; for the direct problem, the BINN solutions coincided with BEM reference solutions. For the shape optimization, we combined a trust-region method based on a parametric BINN, with the shape parameters and the wave number as additional inputs and a check of each candidate by a BINN for the single shape, with a trust-region quasi-Newton refinement with shape gradients from a forward and an adjoint BINN for the current shape. For a strongly reflecting S-bend, this raised the transmission over the whole design band to almost one and reproduced the design of an adjoint-based optimization with the BEM solver.

Several directions remain open. A more accurate parametric network, along the lines suggested in \cref{app:surrogate}, would bring the first phase closer to the optimum, reduce the number of refinement steps, and make the network a cheap surrogate for parameter studies. The objective can be modified to prescribe the modal content of the transmitted wave, e.g., to maximize the transmission into the first mode only, which the optimized S-bend does not preserve. Finally, the boundary formulation is not restricted to two dimensions: for three-dimensional guides and for electromagnetic waveguides governed by Maxwell's equations, the reduction of the dimension by one and the exact treatment of the differential equation are expected to be more advantageous, while direct solvers become more expensive.

\appendix
\section{Consistency of the plain Gauss rule at the singular panel}\label{app:consistency}

\subsection*{Motivation}
The simplest discretization of \cref{prob:bie} approximates all panel integrals in \eqref{eq:discrete-residual}, including those over the panel that contains the collocation point, by the same $m$-point Gauss rule. The single layer kernel, however, has a logarithmic singularity, which a Gauss rule does not resolve. As a consequence, the exact Cauchy data do not satisfy the discrete equations: their discrete residual, i.e., the consistency error, does not vanish. A network that drives the discrete residual to zero therefore approximates the solution of a perturbed problem, and the distance between this solution and the exact Cauchy data is governed by the consistency error, independently of how well the network is trained. Moreover, in contrast to smooth integrands, the error of the Gauss rule at the singular panel cannot be reduced efficiently by increasing the number $m$ of Gauss points. This appendix quantifies the effect: \cref{lem:selfpanel} gives the error of the Gauss rule on the singular panel with an explicit constant, \cref{prop:consistency} shows that it dominates the consistency error on straight boundary parts, and \cref{tab:consistency} confirms the predicted constant. This analysis is the reason why we use product integration in this work, see \cref{sec:quadrature}; the leading error term can also be subtracted directly.

\subsection*{Analysis}
The single layer kernel has the logarithmic singularity: for $x,y\in\R^2$, $x\neq y$,
\begin{equation}\label{eq:log-split}
G(x,y) = -\frac1{2\pi}\log\abs{x-y} + \abs{x-y}^2\log\abs{x-y}\;g_1\big(\abs{x-y}^2\big) + g_2\big(\abs{x-y}^2\big)
\end{equation}
with entire functions $g_1,g_2$, which follows from $H_0^{(1)} = J_0+\ii Y_0$ and the series expansions of $J_0$ and $Y_0$ \cite[§10.8]{DLMF}. The Gauss rule applied to the panel containing the collocation point does not resolve the logarithm. The following lemma quantifies the resulting error.

\begin{lemma}[Self-panel error]\label{lem:selfpanel}
Let $m$ be even, let $f\in C^2([-h/2,h/2])$, and let $Q_h(F) := \tfrac h2\sum\limits_{j=1}^m\omega_jF(\tfrac h2\tau_j)$ denote the $m$-point Gauss rule on $[-h/2,h/2]$. Then
\begin{gather*}
\int_{-h/2}^{h/2}\log\abs{s}\,f(s)\dd s - Q_h\big(\log\abs{\cdot}\,f\big) = \frac h2\,E_m\,f(0) + \mathcal O\big(h^3\abs{\log h}\big)\,\nrm{f''}_\infty,\\
E_m := -2-\sum_{j=1}^m\omega_j\log\abs{\tau_j}.
\end{gather*}
\end{lemma}
\begin{proof}
Substituting $s = \tfrac h2t$ and $\log\abs{s} = \log\tfrac h2+\log\abs{t}$, the error equals $\tfrac h2(e_1+e_2)$ with
\[
e_1 := \log\tfrac h2\Big(\int_{-1}^1F(t)\dd t-\sum_{j=1}^m\omega_jF(\tau_j)\Big), \qquad
e_2 := \int_{-1}^1\log\abs{t}\,F(t)\dd t-\sum_{j=1}^m\omega_j\log\abs{\tau_j}F(\tau_j),
\]
where $F(t) := f(\tfrac h2t)$. Write $F(t) = f(0)+f'(0)\tfrac h2t+\rho(t)$ with $\abs{\rho(t)}\le\tfrac12\nrm{f''}_\infty\tfrac{h^2}4t^2$. The Gauss rule integrates affine functions exactly, so $\abs{e_1}\le\abs{\log\tfrac h2}\,(2+\sum_j\omega_j)\sup\abs\rho = \mathcal O(h^2\abs{\log h})\nrm{f''}_\infty$. In $e_2$, the constant part contributes $f(0)E_m$, using $\int_{-1}^1\log\abs t\dd t = -2$. The linear part vanishes, because $t\log\abs t$ is odd and the Gauss nodes and weights are symmetric. The remainder is bounded by $\sup_t\abs{\rho(t)/t^2}\,\big(\int_{-1}^1t^2\abs{\log\abs t}\dd t+\sum_j\omega_j\tau_j^2\abs{\log\abs{\tau_j}}\big) = \mathcal O(h^2)\nrm{f''}_\infty$. Multiplying by $\tfrac h2$ proves the claim.
\end{proof}

\cref{lem:selfpanel} is an elementary instance of the analysis of quadrature rules for weakly singular integrands, cf.\ \cite{Kress2014}; we state it because the explicit constant is needed below. For odd $m$, the midpoint $\tau = 0$ is a Gauss node, at which the logarithm is not defined; the plain Gauss rule therefore requires even $m$ on the singular panel. The constants are $E_2\approx-0.9014$, $E_4\approx-0.4888$, and $E_8\approx-0.2569$; numerically, $\abs{E_m}$ roughly halves when $m$ is doubled. In contrast to regular integrands, increasing $m$ does not improve the order in $h$.

\begin{proposition}[Consistency on straight sides]\label{prop:consistency}
Let $(\varphi,q)$ be the exact Cauchy data, and assume that $q\circ\gamma$ is real analytic on a neighbourhood of $[0,1]$ for every boundary part. Let $y_i$ be the midpoint of a panel of physical length $\ell_i$ on a straight boundary part. Then, for even $m$, the single-layer contributions of the panels on the same straight part to the discrete residual \eqref{eq:discrete-residual} sum to
\[
-\frac{1}{2\pi}\,\frac{\ell_i}{2}\,E_m\,q(y_i) + \mathcal O\big(h\,\rho^{-2m}\big) + \mathcal O\big(h^3\abs{\log h}\big)\qquad\text{for every }\rho<2+\sqrt3 ,
\]
where the constants depend on $q$, $k$, and $\rho$, but not on $h$ and $m$.
\end{proposition}
\begin{proof}[Sketch of proof]
Since the exact data satisfy \eqref{eq:bie}, the single-layer contribution to $\mathcal R_h(y_i)$ is the sum over all panels of the quadrature errors of $\int G(y_i,\cdot)\,q\dd s$. On a straight part, $\abs{x-y_i} = \abs{\gamma'}\abs{s-\bar s}$ for $x = \gamma(s)$ and $y_i = \gamma(\bar s)$ with constant $\abs{\gamma'}$, and $\ell_i = \abs{\gamma'}h$. On the self panel, \eqref{eq:log-split} and \cref{lem:selfpanel} give the leading term; the constant $\log\abs{\gamma'}$, the term $\abs{x-y}^2\log\abs{x-y}\,g_1$, and the smooth part of the kernel contribute $\mathcal O(h^3\abs{\log h})$. On the $d$-th neighbouring panel, the integrand is analytic in the Bernstein ellipse with parameter $\rho d$ for every $\rho<2+\sqrt3$, and the error bound of the Gauss rule for analytic functions \cite[Thm.~19.3]{Trefethen2019} gives $\mathcal O\big(h(1+\log d)(\rho d)^{-2m}\big)$; the sum over $d$ is dominated by $d = 1$. Panels at a distance of order one from $y_i$ contribute $\mathcal O(h^3)$ for $m\ge2$.
\end{proof}

\begin{remark}
\Cref{prop:consistency} shows that the plain Gauss rule leads to a consistency error of order $\mathcal O(h)$ with the explicit leading term $-\tfrac1{2\pi}\tfrac{\ell_i}2E_mq(y_i)$, which decreases only slowly with $m$. Contributions of panels on other boundary parts, in particular near the corners, and of the double layer are not covered by \cref{prop:consistency}. In the example of \cref{tab:consistency}, the computed residual agrees with the predicted leading term to about $1\%$, so that these contributions are of lower order there. Higher order is obtained by product integration \cite{Kress1991,Kress2014}, by locally corrected rules such as hybrid Gauss--trapezoidal rules \cite{Alpert1999}, or, at the lowest level, by subtracting the leading term of \cref{lem:selfpanel}.
\end{remark}

\subsection*{Numerical verification}
We consider the straight guide of width $w = 1$ and length $L = 3$, i.e., $a^\pm = 0$, $b^\pm = 1$, at $k = 10$; since $3\pi<k<4\pi$, $N^\pm = 3$ modes propagate, and the exact solution is $u = \uinc$ with $T = 1$. We insert its Cauchy data into \eqref{eq:discrete-residual} and compare the maximal residual with the leading term of \cref{prop:consistency}. On the ports, $\ell_i = 1/P$ and $\max_{\Sigma^\pm}\abs{q} = \lambda_1 = \sqrt{100-\pi^2}\approx9.494$; on the walls, $\ell_i = 3/P$ and $\max_{\Gamma}\abs q = \pi$, so both predictions nearly coincide. For the plain Gauss rule, \cref{tab:consistency} shows agreement with the prediction to about $1\%$, first-order convergence in $h$, and the slow decrease with $m$ predicted by $E_m$. With the product integration of \cref{sec:quadrature}, the residual is several orders of magnitude smaller and decreases by factors of about $2^{m+1}$ when $P$ is doubled, i.e., with the observed order $m+1$.

\begin{table}[ht]
\centering
\begin{tabular}{rrrrrcrc}
\toprule
 & & & \multicolumn{3}{c}{plain Gauss rule} & \multicolumn{2}{c}{product integration}\\
\cmidrule(lr){4-6}\cmidrule(lr){7-8}
$P$ & $m$ & $E_m$ & leading term & residual & order & residual & order\\
\midrule
50  & 2 & $-0.9014$ & $1.362\cdot10^{-2}$ & $1.377\cdot10^{-2}$ & -- & $3.99\cdot10^{-4}$ & --\\
100 & 2 & $-0.9014$ & $6.810\cdot10^{-3}$ & $6.866\cdot10^{-3}$ & 1.00 & $4.65\cdot10^{-5}$ & 3.10\\
200 & 2 & $-0.9014$ & $3.405\cdot10^{-3}$ & $3.433\cdot10^{-3}$ & 1.00 & $5.78\cdot10^{-6}$ & 3.01\\
400 & 2 & $-0.9014$ & $1.702\cdot10^{-3}$ & $1.716\cdot10^{-3}$ & 1.00 & $7.76\cdot10^{-7}$ & 2.90\\
50  & 4 & $-0.4888$ & $7.386\cdot10^{-3}$ & $7.384\cdot10^{-3}$ & -- & $1.20\cdot10^{-6}$ & --\\
100 & 4 & $-0.4888$ & $3.693\cdot10^{-3}$ & $3.693\cdot10^{-3}$ & 1.00 & $3.77\cdot10^{-8}$ & 4.99\\
200 & 4 & $-0.4888$ & $1.847\cdot10^{-3}$ & $1.847\cdot10^{-3}$ & 1.00 & $1.18\cdot10^{-9}$ & 5.00\\
200 & 8 & $-0.2569$ & $9.704\cdot10^{-4}$ & $9.704\cdot10^{-4}$ & -- & $1.47\cdot10^{-11}$ & --\\
\bottomrule
\end{tabular}
\caption{Maximal residual $\max_i\abs{\mathcal R_h(y_i)}$ of the exact straight-guide solution, computed by inserting its Cauchy data into \eqref{eq:discrete-residual}, for $P$ panels per boundary part and $m$ Gauss points: plain Gauss rule, compared with the leading term $\tfrac1{2\pi}\tfrac{\ell_i}2\abs{E_m}\abs{q(y_i)}$ of \cref{prop:consistency} with $\abs{q(y_i)}$ replaced by the maximum of $\abs q$ on the respective boundary part, and product integration (\cref{sec:quadrature}); maximum over ports and walls. The observed order is $\log_2$ of the ratio of the residuals for $P/2$ and $P$ panels.}
\label{tab:consistency}
\end{table}

\section{Accuracy of the parametric network inside and outside its trust region}\label{app:surrogate}

\begin{figure}[!htbp]
\centering
\includegraphics[width=0.38\linewidth]{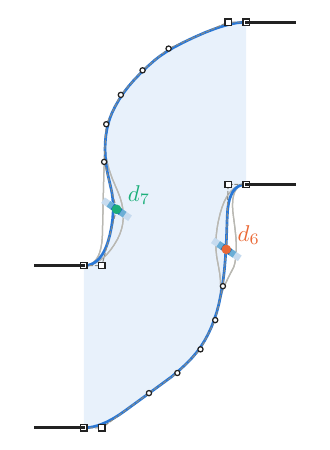}
\caption{Final design of \cref{alg:shape} (blue) with fixed (squares) and free (circles) control points, and the varied control points $d_6$ and $d_7$. The bars show the ranges $\abs{d_6-d_6^\ast},\abs{d_7-d_7^\ast}\le\rho$ for $\rho = 0.014$ (darkest) to $\rho = 0.1$ (lightest); grey: walls of the four corner designs for $\rho = 0.1$.}
\label{fig:surr-cp}
\end{figure}

After training, the parametric network of \cref{alg:shape} evaluates the transmission of a shape near its training shapes at a small fraction of the cost of a BEM solve. Here we examine its accuracy in its last trust region and beyond. We take the network of the last round of \cref{alg:shape} for the S-bend of \cref{sec:numerics-opt}, which was trained on shapes in the trust region of radius $0.014$ around the final design $\mathbf d^\ast$, and vary the two design variables with the largest components of the gradient of the band mean of the transmission at $\mathbf d^\ast$: $d_6$, the last free control point of the lower wall, and $d_7$, the first free control point of the upper wall, see \cref{fig:surr-cp}. Both move along the normal of the initial wall; increasing values move the control point to the upper left, i.e., into the junction for $d_6$ and out of it for $d_7$. On the squares $\abs{d_6-d_6^\ast},\abs{d_7-d_7^\ast}\le\rho$ with $\rho\in\{0.014, 0.03, 0.06, 0.1\}$, with all other design variables fixed, we evaluate the band mean $\bar T_\theta$ of the network on $61\times61$ shapes and the band mean $\bar T_h$ of the BEM solution ($P = 80$, as in the training) on $9\times9$ shapes. The network needs about $2$ ms per shape for the three wave numbers, the BEM solver about $0.7$ s on the same machine.

\begin{figure}[!htbp]
\centering
\begin{subfigure}[b]{\linewidth}
\centering
\includegraphics[width=0.92\linewidth]{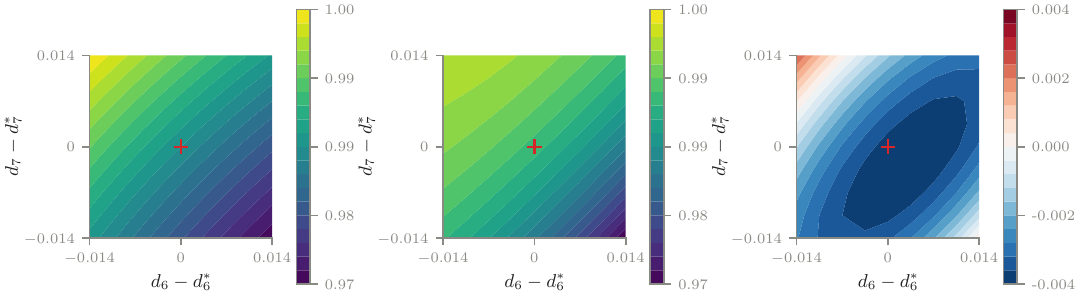}
\caption{$\rho = 0.014$ (last trust region)}\label{fig:surr-0.014}
\end{subfigure}

\medskip
\begin{subfigure}[b]{\linewidth}
\centering
\includegraphics[width=0.92\linewidth]{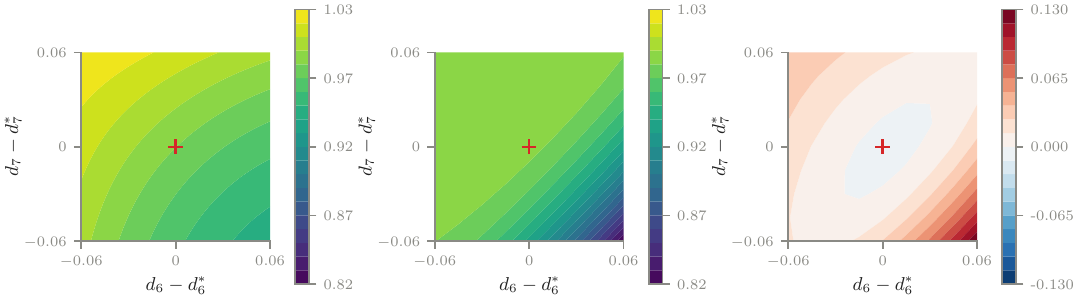}
\caption{$\rho = 0.06$}\label{fig:surr-0.06}
\end{subfigure}

\caption{Band mean of the transmission on the square $\abs{d_6-d_6^\ast},\abs{d_7-d_7^\ast}\le\rho$ around the final design $\mathbf d^\ast$ of \cref{alg:shape} (cross): parametric network of the last round, $\bar T_\theta$ (left), BEM solver, $\bar T_h$ (middle, $P = 80$), and difference $\bar T_\theta-\bar T_h$ (right); common colour scale in the left and middle panels.}
\label{fig:surr-slices}
\end{figure}

\Cref{fig:surr-slices} shows the results for $\rho = 0.014$ and $\rho = 0.06$, \cref{tab:surrogate} for all four squares. In the last trust region, $\rho = 0.014$, the network reproduces the landscape of $\bar T_h$, i.e., the direction in which the transmission increases and its range, with an error below $4\cdot10^{-3}$. This suffices to identify improving designs, as in the rounds of \cref{alg:shape}. The error, however, is not constant across the square: the slope of $\bar T_\theta$ differs from that of $\bar T_h$, which is the error of the gradient of the network discussed in \cref{sec:numerics-opt}, and which \cref{alg:refine} avoids. Beyond the last trust region, the network extrapolates. For $\rho = 0.03$, its mean error is still $4\cdot10^{-3}$, but in a corner it predicts $\bar T_\theta>1$, which contradicts the energy balance (\cref{lem:energy}), see \cref{tab:surrogate}. For $\rho = 0.06$ and $\rho = 0.1$, it does not reproduce the decrease of the transmission when both walls are moved into the junction at their bends, where $\bar T_h$ drops to $0.60$. This is expected, since in the last round, the network was trained only on shapes of the smallest square.

The accuracy is limited by the training of the network rather than by the interpolation between the training shapes alone. The mean squared residual of the integral equations on the training shapes decreases with the size of the trust region, but remains above that of a BINN for a single shape, see \cref{tab:surrogate-residual}; at the centre of the last trust region, which belongs to the training shapes, the network predicts $\bar T_\theta = 0.985$, whereas the check gives $0.989$. In additional tests at $\mathbf d^\ast$, neither $96$ instead of $32$ training shapes nor $10^4$ instead of $2000$ Adam steps improved the gradient of the network. This points to the representation of the dependence on $\mathbf d$ by a fully connected network as the limiting factor, and suggests the following improvements. First, the network can separate the dependence on the shape and the wave number from that on the curve parameter, e.g., $\psi_\theta(t;\mathbf d,k) = \sum_{r=1}^{R}\mathcal N^{\mathrm c}_r(\mathbf d,k)\,\mathcal N^{\mathrm b}_r(t)$ with a coefficient network $\mathcal N^{\mathrm c}$ and a basis network $\mathcal N^{\mathrm b}$, as in DeepONets \cite{LuJinPangZhangKarniadakis2021}. Such architectures exploit that the solutions for neighbouring shapes are close to a low-dimensional space, in the spirit of reduced basis methods \cite{HesthavenRozzaStamm2016}. Second, the shape gradients provided by the adjoint BINN (\cref{sec:refinement}) at some of the training shapes can enter the loss, so that the network is trained on the slope of the transmission as well. Third, the training shapes can be sampled along the dominant directions of the dependence of $\bar T$ on $\mathbf d$, cf.\ active subspaces \cite{Constantine2015}; here, the landscape is elongated along the diagonal of the $(d_6,d_7)$-plane. With such improvements, the parametric network could be more accurate in larger trust regions, which would reduce the number of rounds of \cref{alg:shape} and the need for the refinement, and would make it a cheap surrogate for parameter studies.

\begin{table}[ht]
\centering
\begin{tabular}{ccccc}
\toprule
$\rho$ & range of $\bar T_h$ & range of $\bar T_\theta$ & $\max\abs{\bar T_\theta-\bar T_h}$ & mean $\abs{\bar T_\theta-\bar T_h}$\\
\midrule
0.014 & $[0.974, 0.994]$ & $[0.975, 0.996]$ & $4.0\cdot10^{-3}$ & $2.7\cdot10^{-3}$\\
0.03 & $[0.939, 0.994]$ & $[0.964, 1.008]$ & $2.4\cdot10^{-2}$ & $3.9\cdot10^{-3}$\\
0.06 & $[0.818, 0.995]$ & $[0.948, 1.027]$ & $1.3\cdot10^{-1}$ & $1.9\cdot10^{-2}$\\
0.1 & $[0.605, 0.995]$ & $[0.938, 1.046]$ & $3.3\cdot10^{-1}$ & $5.5\cdot10^{-2}$\\
\bottomrule
\end{tabular}
\caption{Band mean of the transmission of the parametric network, $\bar T_\theta$, and of the BEM solution, $\bar T_h$, on the squares of \cref{fig:surr-slices}; the errors are evaluated on the $9\times9$ shapes of the BEM solution.}
\label{tab:surrogate}
\end{table}

\begin{table}[ht]
\centering
\begin{tabular}{lcccccc}
\toprule
trust-region radius $\rho_\ell$ & 0.3 & 0.11 & 0.056 & 0.028 & 0.014 & single shape\\
\midrule
mean squared residual & $4.3\cdot10^{-3}$ & $2.2\cdot10^{-3}$ & $5.6\cdot10^{-4}$ & $2\cdot10^{-4}$ & $3\cdot10^{-5}$ & $5\cdot10^{-7}$\\
\bottomrule
\end{tabular}
\caption{Mean squared residual of the integral equations after the training of the parametric network on the shapes of the trust region of radius $\rho_\ell$ in \cref{alg:shape}, and of a forward BINN trained for a single shape.}
\label{tab:surrogate-residual}
\end{table}

\section{Role of the bending energy}\label{app:regularization}

\begin{figure}[!htbp]
\centering
\begin{subfigure}[b]{0.32\linewidth}
\centering
\includegraphics[width=0.75\linewidth]{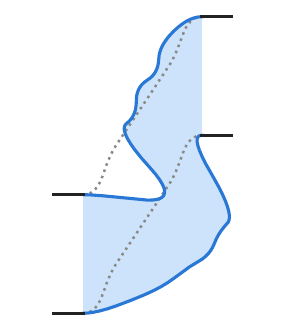}
\caption{$\alpha_{\mathrm b} = 0$, $\mathcal C = 123$}\label{fig:reg-0}
\end{subfigure}\hfill
\begin{subfigure}[b]{0.32\linewidth}
\centering
\includegraphics[width=0.75\linewidth]{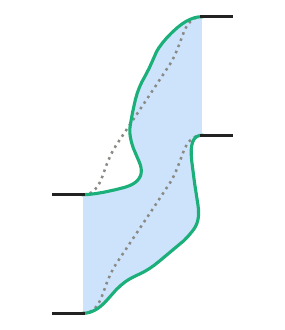}
\caption{$\alpha_{\mathrm b} = 10^{-3}$, $\mathcal C = 42$}\label{fig:reg-1e-3}
\end{subfigure}\hfill
\begin{subfigure}[b]{0.32\linewidth}
\centering
\includegraphics[width=0.75\linewidth]{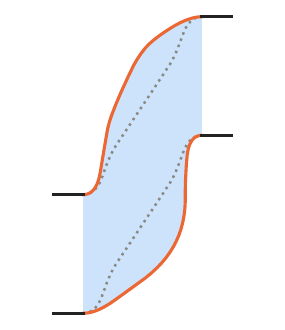}
\caption{$\alpha_{\mathrm b} = 3\cdot10^{-3}$, $\mathcal C = 26$}\label{fig:reg-3e-3}
\end{subfigure}

\medskip
\begin{subfigure}[b]{0.46\linewidth}
\centering
\includegraphics[width=\linewidth]{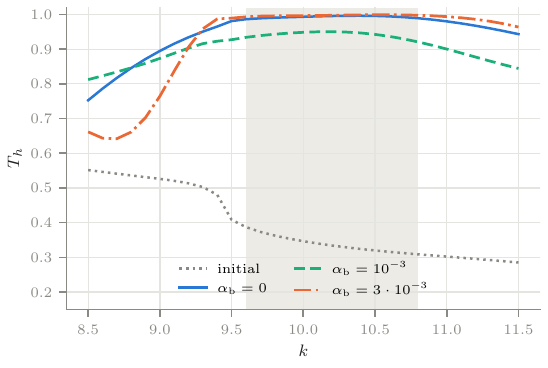}
\caption{transmission $T_h(k)$}\label{fig:reg-T}
\end{subfigure}
\caption{Role of the bending energy: S-bend of \cref{sec:numerics-opt}, band $K = \{9.6, 10.2, 10.8\}$ (shaded), optimized with the BEM solver and adjoint gradients. (a)--(c) Initial (grey, dotted) and optimized walls for increasing weights of the bending energy, with band means $0.990$, $0.935$, and $0.996$ of the transmission; (c) is the benchmark of \cref{sec:numerics-opt}. (d) Transmission $T_h(k)$ of the initial design and of the designs (a)--(c), computed with the BEM solver ($P = 100$).}
\label{fig:regularization}
\end{figure}

To illustrate the role of the bending energy in \eqref{eq:optimization}, we optimize the S-bend of \cref{sec:numerics-opt} with the BEM solver and adjoint gradients, as for the benchmark, for the weights $\alpha_{\mathrm b}\in\{0, 10^{-3}, 3\cdot10^{-3}\}$, all started from the initial design and continued until L-BFGS-B makes no further progress, see \cref{fig:regularization}. Without regularization, $\alpha_{\mathrm b} = 0$, the optimizer produces irregular walls with a sharp kink of the upper wall ($\mathcal C = 123$) and reaches the band mean $0.990$ of the transmission. With $\alpha_{\mathrm b} = 10^{-3}$, the walls are smoother ($\mathcal C = 42$), but the upper wall bulges into the junction behind the left port, and the band mean is only $0.935$. With $\alpha_{\mathrm b} = 3\cdot10^{-3}$, the walls are smooth ($\mathcal C = 26$), and the band mean $0.996$ is the highest of the three. In this example, the bending energy thus not only yields smooth walls, which are less sensitive to perturbations, see \cref{rem:broadband}, but also leads the gradient-based optimization to a better local maximum.

\section*{Declaration of generative AI use}
During the preparation of this work, the authors used Claude (Anthropic) to improve the language and readability of parts of the manuscript, and to help optimize and clean parts of the source code. After using this tool, the authors reviewed and edited the content as needed and take full responsibility for the content of the published article.

\section*{Acknowledgments}
\noindent M.~Elasmi (during his stay at KIT) and T.~Laufer acknowledge financial support by the German Research Foundation (DFG) through the Research Training Group 2218 SiMET – Simulation of Mechano-Electro-Thermal processes in Lithium-ion Batteries, project number 281041241. \\
W.~Dörfler gratefully acknowledges the support of the Deutsche
Forschungsgemeinschaft (DFG) within the SFB 1173 “Wave
Phenomena” (Project-ID 258734477).

\bibliographystyle{siamplain}
\bibliography{references}

@book{Collin1991,
  author    = {Collin, Robert E.},
  title     = {Field Theory of Guided Waves},
  edition   = {2},
  publisher = {IEEE Press},
  address   = {New York},
  year      = {1991}
}

@article{Goldstein1982,
  author  = {Goldstein, Charles I.},
  title   = {A finite element method for solving {H}elmholtz type equations in waveguides and other unbounded domains},
  journal = {Mathematics of Computation},
  volume  = {39},
  number  = {160},
  pages   = {309--324},
  year    = {1982},
  doi     = {10.1090/S0025-5718-1982-0669632-7}
}

@article{KellerGivoli1989,
  author  = {Keller, Joseph B. and Givoli, Dan},
  title   = {Exact non-reflecting boundary conditions},
  journal = {Journal of Computational Physics},
  volume  = {82},
  number  = {1},
  pages   = {172--192},
  year    = {1989},
  doi     = {10.1016/0021-9991(89)90041-7}
}

@article{HarariEtAl1998,
  author  = {Harari, Isaac and Patlashenko, Igor and Givoli, Dan},
  title   = {Dirichlet-to-{N}eumann maps for unbounded wave guides},
  journal = {Journal of Computational Physics},
  volume  = {143},
  number  = {1},
  pages   = {200--223},
  year    = {1998},
  doi     = {10.1006/jcph.1998.5960}
}

@article{EvansLevitinVassiliev1994,
  author  = {Evans, David V. and Levitin, Michael and Vassiliev, Dmitri},
  title   = {Existence theorems for trapped modes},
  journal = {Journal of Fluid Mechanics},
  volume  = {261},
  pages   = {21--31},
  year    = {1994},
  doi     = {10.1017/S0022112094000236}
}

@article{LintonMcIver2007,
  author  = {Linton, Chris M. and McIver, Phil},
  title   = {Embedded trapped modes in water waves and acoustics},
  journal = {Wave Motion},
  volume  = {45},
  number  = {1--2},
  pages   = {16--29},
  year    = {2007},
  doi     = {10.1016/j.wavemoti.2007.04.009}
}

@article{Ott:2015,
    author = {Ott, Julian},
    doi = {10.1007/s00245-014-9273-1},
    fjournal = {Applied Mathematics and Optimization},
    issn = {0095-4616},
    journal = {Appl. Math. Optim.},
    mrclass = {49J20 (35J05 35P25 35R35 49Q10)},
    mrnumber = {3369399},
    mrreviewer = {Dinh Nho H\`ao},
    number = {1},
    pages = {101--146},
    title = {Domain optimization for an acoustic waveguide scattering problem},
    volume = {72},
    year = {2015}}

@mastersthesis{Laufer2023,
  author = {Laufer, Tim},
  title  = {Form-{O}ptimierung einer {W}ellenleiterverbindung mittels {P}hysics-{I}nformed {N}eural {N}etworks},
  school = {Karlsruhe Institute of Technology},
  year   = {2023}
}

@ARTICLE{DoerflerElasmiLaufer2026,
AUTHOR={D{\"o}rfler, Willy and Elasmi, Mehdi and Laufer, Tim},
TITLE={Taper-based scattering formulation of the {Helmholtz} equation to
improve the training process of Physics-Informed Neural Networks},
JOURNAL={Examples and Counterexamples},
VOLUME={9},
PAGES={100210},
YEAR=2026,
DOI={10.1016/j.exco.2025.100210},
notes={Published online 06.12.2025},
}

@book{ColtonKress2019,
  author    = {Colton, David and Kress, Rainer},
  title     = {Inverse Acoustic and Electromagnetic Scattering Theory},
  edition   = {4},
  series    = {Applied Mathematical Sciences},
  volume    = {93},
  publisher = {Springer},
  address   = {Cham},
  year      = {2019},
  doi       = {10.1007/978-3-030-30351-8}
}

@book{Kress2014,
  author    = {Kress, Rainer},
  title     = {Linear Integral Equations},
  edition   = {3},
  series    = {Applied Mathematical Sciences},
  volume    = {82},
  publisher = {Springer},
  address   = {New York},
  year      = {2014},
  doi       = {10.1007/978-1-4614-9593-2}
}

@book{McLean2000,
  author    = {McLean, William},
  title     = {Strongly Elliptic Systems and Boundary Integral Equations},
  publisher = {Cambridge University Press},
  address   = {Cambridge},
  year      = {2000}
}

@book{SauterSchwab2011,
  author    = {Sauter, Stefan A. and Schwab, Christoph},
  title     = {Boundary Element Methods},
  series    = {Springer Series in Computational Mathematics},
  volume    = {39},
  publisher = {Springer},
  address   = {Berlin},
  year      = {2011},
  doi       = {10.1007/978-3-540-68093-2}
}

@book{Steinbach2008,
  author    = {Steinbach, Olaf},
  title     = {Numerical Approximation Methods for Elliptic Boundary Value Problems},
  publisher = {Springer},
  address   = {New York},
  year      = {2008},
  doi       = {10.1007/978-0-387-68805-3}
}

@article{Costabel1988,
  author  = {Costabel, Martin},
  title   = {Boundary integral operators on {L}ipschitz domains: elementary results},
  journal = {SIAM Journal on Mathematical Analysis},
  volume  = {19},
  number  = {3},
  pages   = {613--626},
  year    = {1988},
  doi     = {10.1137/0519043}
}

@article{Kress1991,
  author  = {Kress, Rainer},
  title   = {Boundary integral equations in time-harmonic acoustic scattering},
  journal = {Mathematical and Computer Modelling},
  volume  = {15},
  number  = {3--5},
  pages   = {229--243},
  year    = {1991},
  doi     = {10.1016/0895-7177(91)90068-I}
}

@article{Alpert1999,
  author  = {Alpert, Bradley K.},
  title   = {Hybrid {G}auss-trapezoidal quadrature rules},
  journal = {SIAM Journal on Scientific Computing},
  volume  = {20},
  number  = {5},
  pages   = {1551--1584},
  year    = {1999},
  doi     = {10.1137/S1064827597325141}
}

@book{LionsMagenes1972,
  author    = {Lions, Jacques-Louis and Magenes, Enrico},
  title     = {Non-Homogeneous Boundary Value Problems and Applications, Vol. {I}},
  series    = {Grundlehren der mathematischen Wissenschaften},
  volume    = {181},
  publisher = {Springer},
  address   = {Berlin},
  year      = {1972}
}

@book{Grisvard1985,
  author    = {Grisvard, Pierre},
  title     = {Elliptic Problems in Nonsmooth Domains},
  publisher = {Pitman},
  address   = {Boston},
  year      = {1985}
}

@book{Trefethen2019,
  author    = {Trefethen, Lloyd N.},
  title     = {Approximation Theory and Approximation Practice},
  edition   = {Extended},
  publisher = {SIAM},
  address   = {Philadelphia},
  year      = {2019}
}

@misc{DLMF,
  key          = {DLMF},
  title        = {{\it NIST Digital Library of Mathematical Functions}},
  howpublished = {\url{https://dlmf.nist.gov/}},
  note         = {F.~W.~J. Olver, A.~B. Olde Daalhuis, D.~W. Lozier, B.~I. Schneider, R.~F. Boisvert, C.~W. Clark, B.~R. Miller, B.~V. Saunders, H.~S. Cohl, and M.~A. McClain, eds.}
}

@book{PieglTiller1997,
  author    = {Piegl, Les and Tiller, Wayne},
  title     = {The {NURBS} Book},
  edition   = {2},
  publisher = {Springer},
  address   = {Berlin},
  year      = {1997},
  doi       = {10.1007/978-3-642-59223-2}
}

@article{HughesCottrellBazilevs2005,
  author  = {Hughes, Thomas J. R. and Cottrell, John A. and Bazilevs, Yuri},
  title   = {Isogeometric analysis: {CAD}, finite elements, {NURBS}, exact geometry and mesh refinement},
  journal = {Computer Methods in Applied Mechanics and Engineering},
  volume  = {194},
  number  = {39--41},
  pages   = {4135--4195},
  year    = {2005},
  doi     = {10.1016/j.cma.2004.10.008}
}

@book{SokolowskiZolesio1992,
  author    = {Soko{\l}owski, Jan and Zol{\'e}sio, Jean-Paul},
  title     = {Introduction to Shape Optimization},
  series    = {Springer Series in Computational Mathematics},
  volume    = {16},
  publisher = {Springer},
  address   = {Berlin},
  year      = {1992},
  doi       = {10.1007/978-3-642-58106-9}
}

@book{DelfourZolesio2011,
  author    = {Delfour, Michel C. and Zol{\'e}sio, Jean-Paul},
  title     = {Shapes and Geometries},
  edition   = {2},
  publisher = {SIAM},
  address   = {Philadelphia},
  year      = {2011},
  doi       = {10.1137/1.9780898719826}
}

@article{GilesPierce2000,
  author  = {Giles, Michael B. and Pierce, Niles A.},
  title   = {An introduction to the adjoint approach to design},
  journal = {Flow, Turbulence and Combustion},
  volume  = {65},
  pages   = {393--415},
  year    = {2000},
  doi     = {10.1023/A:1011430410075}
}

@article{JensenSigmund2011,
  author  = {Jensen, Jakob S. and Sigmund, Ole},
  title   = {Topology optimization for nano-photonics},
  journal = {Laser \& Photonics Reviews},
  volume  = {5},
  number  = {2},
  pages   = {308--321},
  year    = {2011},
  doi     = {10.1002/lpor.201000014}
}

@article{RaissiPerdikarisKarniadakis2019,
  author  = {Raissi, Maziar and Perdikaris, Paris and Karniadakis, George E.},
  title   = {Physics-informed neural networks: A deep learning framework for solving forward and inverse problems involving nonlinear partial differential equations},
  journal = {Journal of Computational Physics},
  volume  = {378},
  pages   = {686--707},
  year    = {2019},
  doi     = {10.1016/j.jcp.2018.10.045}
}

@article{McClennyBragaNeto2023,
  author  = {McClenny, Levi D. and Braga-Neto, Ulisses M.},
  title   = {Self-adaptive physics-informed neural networks},
  journal = {Journal of Computational Physics},
  volume  = {474},
  pages   = {111722},
  year    = {2023},
  doi     = {10.1016/j.jcp.2022.111722}
}

@inproceedings{Rahaman2019,
  author    = {Rahaman, Nasim and Baratin, Aristide and Arpit, Devansh and Draxler, Felix and Lin, Min and Hamprecht, Fred and Bengio, Yoshua and Courville, Aaron},
  title     = {On the spectral bias of neural networks},
  booktitle = {Proceedings of the 36th International Conference on Machine Learning},
  series    = {Proceedings of Machine Learning Research},
  volume    = {97},
  pages     = {5301--5310},
  year      = {2019}
}

@article{WangYuPerdikaris2022,
  author  = {Wang, Sifan and Yu, Xinling and Perdikaris, Paris},
  title   = {When and why {PINNs} fail to train: A neural tangent kernel perspective},
  journal = {Journal of Computational Physics},
  volume  = {449},
  pages   = {110768},
  year    = {2022},
  doi     = {10.1016/j.jcp.2021.110768}
}

@article{LinEtAl2023BINet,
  author  = {Lin, Guochang and Hu, Pipi and Chen, Fukai and Chen, Xiang and Chen, Junqing and Wang, Jun and Shi, Zuoqiang},
  title   = {{BINet}: Learn to solve partial differential equations with boundary integral networks},
  journal = {CSIAM Transactions on Applied Mathematics},
  volume  = {4},
  number  = {2},
  pages   = {275--305},
  year    = {2023},
  doi     = {10.4208/csiam-am.SO-2022-0014}
}

@article{SunEtAl2023BINN,
  author  = {Sun, Jia and Liu, Yinghua and Wang, Yizheng and Yao, Zhenhan and Zheng, Xiaoping},
  title   = {{BINN}: A deep learning approach for computational mechanics problems based on boundary integral equations},
  journal = {Computer Methods in Applied Mechanics and Engineering},
  volume  = {410},
  pages   = {116012},
  year    = {2023},
  doi     = {10.1016/j.cma.2023.116012}
}

@article{QuEtAl2024,
  author  = {Qu, Wenzhen and Gu, Yan and Zhao, Shengdong and Wang, Fajie and Lin, Ji},
  title   = {Boundary integrated neural networks and code for acoustic radiation and scattering},
  journal = {International Journal of Mechanical System Dynamics},
  volume  = {4},
  number  = {2},
  pages   = {131--141},
  year    = {2024},
  doi     = {10.1002/msd2.12109}
}

@article{NagyHuberRoth2024,
  author  = {Nagy-Huber, Monika and Roth, Volker},
  title   = {Physics-informed boundary integral networks ({PIBI-Nets}): A data-driven approach for solving partial differential equations},
  journal = {Journal of Computational Science},
  volume  = {81},
  pages   = {102355},
  year    = {2024},
  doi     = {10.1016/j.jocs.2024.102355}
}

@article{SunSenguptaJuniper2023,
  author  = {Sun, Yubiao and Sengupta, Ushnish and Juniper, Matthew},
  title   = {Physics-informed deep learning for simultaneous surrogate modeling and {PDE}-constrained optimization of an airfoil geometry},
  journal = {Computer Methods in Applied Mechanics and Engineering},
  volume  = {411},
  pages   = {116042},
  year    = {2023},
  doi     = {10.1016/j.cma.2023.116042}
}

@article{KingmaBa2015,
title={Adam: A Method for Stochastic Optimization},
author={Diederik P. Kingma and Jimmy Ba},
journal={CoRR},
year={2014},
volume={abs/1412.6980},
url={https://api.semanticscholar.org/CorpusID:6628106}
}

@inproceedings{GlorotBengio2010,
  author    = {Glorot, Xavier and Bengio, Yoshua},
  title     = {Understanding the difficulty of training deep feedforward neural networks},
  booktitle = {Proceedings of the Thirteenth International Conference on Artificial Intelligence and Statistics},
  series    = {Proceedings of Machine Learning Research},
  volume    = {9},
  pages     = {249--256},
  year      = {2010}
}

@inproceedings{PaszkeEtAl2019,
  author    = {Paszke, Adam and others},
  title     = {{PyTorch}: An imperative style, high-performance deep learning library},
  booktitle = {Advances in Neural Information Processing Systems 32},
  pages     = {8024--8035},
  year      = {2019}
}

@article{LiuNocedal1989,
  author  = {Liu, Dong C. and Nocedal, Jorge},
  title   = {On the limited memory {BFGS} method for large scale optimization},
  journal = {Mathematical Programming},
  volume  = {45},
  number  = {1--3},
  pages   = {503--528},
  year    = {1989},
  doi     = {10.1007/BF01589116}
}

@article{ByrdEtAl1995,
  author  = {Byrd, Richard H. and Lu, Peihuang and Nocedal, Jorge and Zhu, Ciyou},
  title   = {A limited memory algorithm for bound constrained optimization},
  journal = {SIAM Journal on Scientific Computing},
  volume  = {16},
  number  = {5},
  pages   = {1190--1208},
  year    = {1995},
  doi     = {10.1137/0916069}
}

@article{Sobol1967,
  author  = {Sobol', Ilya M.},
  title   = {On the distribution of points in a cube and the approximate evaluation of integrals},
  journal = {USSR Computational Mathematics and Mathematical Physics},
  volume  = {7},
  number  = {4},
  pages   = {86--112},
  year    = {1967},
  doi     = {10.1016/0041-5553(67)90144-9}
}

@book{ConnGouldToint2000,
  author    = {Conn, Andrew R. and Gould, Nicholas I. M. and Toint, Philippe L.},
  title     = {Trust-Region Methods},
  series    = {MPS-SIAM Series on Optimization},
  publisher = {SIAM},
  address   = {Philadelphia},
  year      = {2000},
  doi       = {10.1137/1.9780898719857}
}

@book{NocedalWright2006,
  author    = {Nocedal, Jorge and Wright, Stephen J.},
  title     = {Numerical Optimization},
  edition   = {2},
  series    = {Springer Series in Operations Research and Financial Engineering},
  publisher = {Springer},
  address   = {New York},
  year      = {2006},
  doi       = {10.1007/978-0-387-40065-5}
}

@article{VirtanenEtAl2020,
  author  = {Virtanen, Pauli and Gommers, Ralf and Oliphant, Travis E. and others},
  title   = {{SciPy} 1.0: fundamental algorithms for scientific computing in {Python}},
  journal = {Nature Methods},
  volume  = {17},
  number  = {3},
  pages   = {261--272},
  year    = {2020},
  doi     = {10.1038/s41592-019-0686-2}
}

@article{HelsingOjala2008,
  author  = {Helsing, Johan and Ojala, Rikard},
  title   = {On the evaluation of layer potentials close to their sources},
  journal = {Journal of Computational Physics},
  volume  = {227},
  number  = {5},
  pages   = {2899--2921},
  year    = {2008},
  doi     = {10.1016/j.jcp.2007.11.024}
}

@book{Atkinson1997,
  author    = {Atkinson, Kendall E.},
  title     = {The Numerical Solution of Integral Equations of the Second Kind},
  series    = {Cambridge Monographs on Applied and Computational Mathematics},
  publisher = {Cambridge University Press},
  address   = {Cambridge},
  year      = {1997},
  doi       = {10.1017/CBO9780511626340}
}

@book{GriewankWalther2008,
  author    = {Griewank, Andreas and Walther, Andrea},
  title     = {Evaluating Derivatives: Principles and Techniques of Algorithmic Differentiation},
  edition   = {2},
  publisher = {SIAM},
  address   = {Philadelphia},
  year      = {2008},
  doi       = {10.1137/1.9780898717761}
}

@book{KrantzParks2013,
  author    = {Krantz, Steven G. and Parks, Harold R.},
  title     = {The Implicit Function Theorem: History, Theory, and Applications},
  series    = {Modern Birkh{\"a}user Classics},
  publisher = {Birkh{\"a}user},
  address   = {New York},
  year      = {2013},
  doi       = {10.1007/978-1-4614-5981-1}
}

@article{Bengio2000,
  author  = {Bengio, Yoshua},
  title   = {Gradient-based optimization of hyperparameters},
  journal = {Neural Computation},
  volume  = {12},
  number  = {8},
  pages   = {1889--1900},
  year    = {2000},
  doi     = {10.1162/089976600300015187}
}

@article{WangYinZhangYang2024,
  author  = {Wang, Xili and Yin, Pengfei and Zhang, Bo and Yang, Chao},
  title   = {{AONN-2}: An adjoint-oriented neural network method for {PDE}-constrained shape optimization},
  journal = {Journal of Computational Physics},
  volume  = {513},
  pages   = {113160},
  year    = {2024},
  doi     = {10.1016/j.jcp.2024.113160}
}

@article{LuJinPangZhangKarniadakis2021,
  author  = {Lu, Lu and Jin, Pengzhan and Pang, Guofei and Zhang, Zhongqiang and Karniadakis, George Em},
  title   = {Learning nonlinear operators via {DeepONet} based on the universal approximation theorem of operators},
  journal = {Nature Machine Intelligence},
  volume  = {3},
  pages   = {218--229},
  year    = {2021},
  doi     = {10.1038/s42256-021-00302-5}
}

@book{HesthavenRozzaStamm2016,
  author    = {Hesthaven, Jan S. and Rozza, Gianluigi and Stamm, Benjamin},
  title     = {Certified Reduced Basis Methods for Parametrized Partial Differential Equations},
  series    = {SpringerBriefs in Mathematics},
  publisher = {Springer},
  address   = {Cham},
  year      = {2016},
  doi       = {10.1007/978-3-319-22470-1}
}

@book{Constantine2015,
  author    = {Constantine, Paul G.},
  title     = {Active Subspaces: Emerging Ideas for Dimension Reduction in Parameter Studies},
  publisher = {SIAM},
  address   = {Philadelphia, PA},
  year      = {2015},
  doi       = {10.1137/1.9781611973860}
}

@article{DoerflerNuernberg2019,
  author  = {D{\"o}rfler, Willy and N{\"u}rnberg, Robert},
  title   = {Discrete gradient flows for general curvature energies},
  journal = {SIAM J. Sci. Comput.},
  volume  = {41},
  number  = {3},
  pages   = {A2012--A2036},
  year    = {2019},
  doi     = {10.1137/18M122844X}
}

\end{document}